\documentclass[11pt,a4paper]{article}
\usepackage[margin=2.5cm]{geometry}
\usepackage[T1]{fontenc}
\usepackage{lmodern,amsmath,amssymb,amsthm,microtype}
\usepackage[hidelinks]{hyperref}
\hypersetup{
  pdftitle={The diffusion exponent of the critical almost Mathieu operator},
  pdfauthor={Jiyang Li and Jiangong You},
  pdflang={en}
}
\numberwithin{equation}{section}
\newtheorem{theorem}{Theorem}[section]
\newtheorem{lemma}[theorem]{Lemma}
\newtheorem*{sampling}{Lemma}
\newtheorem{proposition}[theorem]{Proposition}
\theoremstyle{remark}
\newtheorem{remark}[theorem]{Remark}
\makeatletter
\AddToHook{env/thebibliography/begin}{\@secpenalty=100\relax}

\AddToHook{env/lemma/begin}{\postdisplaypenalty=10000\@endparpenalty=10000\relax}
\AddToHook{env/sampling/begin}{%
  \postdisplaypenalty=10000\@beginparpenalty=10000\@endparpenalty=10000\relax}
\AddToHook{env/proposition/begin}{\postdisplaypenalty=10000\@endparpenalty=10000\relax}
\AddToHook{env/proof/begin}{\@beginparpenalty=10000\relax}
\AddToHook{env/theorem/begin}{\postdisplaypenalty=10000\relax}
\AddToHook{env/remark/begin}{\postdisplaypenalty=10000\relax}
\makeatother

\AtBeginDocument{%
  \setlength{\abovedisplayskip}{9.2pt plus 3pt minus 4.5pt}%
  \setlength{\belowdisplayskip}{9.2pt plus 3pt minus 4.5pt}%
  \setlength{\abovedisplayshortskip}{2pt plus 2pt minus 2pt}%
  \setlength{\belowdisplayshortskip}{6pt plus 3pt minus 3pt}%
  \setlength{\topsep}{7pt plus 3pt minus 3pt}%
}

\title{The diffusion exponent of the critical almost Mathieu operator}
\author{Jiyang Li and Jiangong You}
\date{}

\begin{document}
\maketitle
\begin{abstract}
For the critical almost Mathieu operator, we prove that the phase-averaged second moment grows as $t^{1+o(1)}$ as $t\to\infty$ for every frequency in an explicit set of full Lebesgue measure. Hence both the lower and upper second-moment transport exponents equal $1/2$ without time averaging. The proof uses the signed-sine Jacobi representation and a comparison across continued-fraction scales.
\end{abstract}

\section{Introduction}
\subsection{Main results}
Let $\mathbb{T}=\mathbb{R}/\mathbb{Z}$ be equipped with normalized Lebesgue measure. For $\lambda\in\mathbb{R}$, an irrational frequency $\alpha\in(0,1)$, and a phase $\theta\in\mathbb{T}$, the almost Mathieu operator is defined on $\ell^{2}(\mathbb{Z})$ by
\begin{equation}\label{1.1}
    (H_{\lambda,\alpha,\theta}u)_{n}=u_{n+1}+u_{n-1}+2\lambda\cos\bigl(2\pi(\theta+n\alpha)\bigr)u_{n},\qquad n\in\mathbb{Z}.
\end{equation}
We set $\lambda=1$ and write $H_{\alpha,\theta}=H_{1,\alpha,\theta}$ (shifting $\theta$ by $1/2$ covers $\lambda=-1$). For the initial state $\delta_{0}$, define the phase-averaged second moment
\begin{equation}\label{1.2}
    m_{\alpha}(t)=\int_{\mathbb{T}}\sum_{n\in\mathbb{Z}}n^{2}\bigl|\langle\delta_{n},e^{-itH_{\alpha,\theta}}\delta_{0}\rangle\bigr|^{2}\,\mathrm{d}\theta
\end{equation}
and the lower and upper transport exponents
\begin{equation}\label{1.3}
    \beta_{2}^{-}(\alpha)=\liminf_{t\to\infty}\frac{\log(1+m_{\alpha}(t))}{2\log t},\qquad
    \beta_{2}^{+}(\alpha)=\limsup_{t\to\infty}\frac{\log(1+m_{\alpha}(t))}{2\log t},
\end{equation}
without time averaging.

Let $p_{n}/q_{n}$ be the convergents of $\alpha=[0;a_{1},a_{2},\ldots]$, starting with $p_{0}/q_{0}=0/1$. Let $\mathcal{F}$ consist of the irrationals $\alpha\in(0,1)$ for which there is a $C_{\alpha}>0$ such that, for all sufficiently large $n$,
\begin{equation}\label{1.4}
    a_{n}\leqslant C_{\alpha}n^{2},\qquad \log q_{n}\leqslant C_{\alpha}n,
\end{equation}
and there is a strictly increasing sequence of positive integers $n_{j}$ satisfying
\begin{equation}\label{1.5}
    a_{n_{j}+1}\geqslant\frac{n_{j}}{\sqrt{\log(n_{j}+2)}},\qquad
    \frac{\log q_{n_{j+1}}}{\log q_{n_{j}}}\longrightarrow 1.
\end{equation}
Condition \eqref{1.5} excludes bounded-type frequencies, while Proposition~\ref{p7.1} gives $\mathcal{F}$ full Lebesgue measure.

\begin{theorem}\leavevmode\label{t1.1}%
For every $\alpha\in\mathcal{F}$,
\begin{equation}\label{1.6}
    m_{\alpha}(t)=t^{1+o(1)}\qquad\text{as }t\to\infty,
\end{equation}
or equivalently,
\begin{equation}\label{1.7}
    \beta_{2}^{-}(\alpha)=\beta_{2}^{+}(\alpha)=\frac{1}{2}.
\end{equation}
\end{theorem}

The following upper bound holds for every irrational $\alpha$.\nopagebreak
\begin{theorem}\leavevmode\label{t1.2}%
There are absolute constants $C,v>0$ such that for every irrational $\alpha$,
\begin{equation}\label{1.8}
    m_{\alpha}(t)\leqslant Ct\Biggl(1+\sum_{q_{n}\leqslant vt}\biggl(\frac{q_{n+1}}{q_{n}}\biggr)^{2}\Biggr),\qquad t\geqslant 2.
\end{equation}
\end{theorem}

Write $\|x\|_{\mathbb{T}}=\operatorname{dist}(x,\mathbb{Z})$.
\begin{remark}\leavevmode\label{r1.3}%
Suppose $\alpha$ satisfies the strong Diophantine condition
\begin{equation}\label{1.9}
    \|k\alpha\|_{\mathbb{T}}\geqslant\frac{\gamma}{|k|[\log(2|k|)]^{\tau}},\qquad k\in\mathbb{Z}\setminus\{0\},
\end{equation}
for some $\gamma>0$ and $\tau>1$. Then for all sufficiently large $t$,
\begin{equation}\label{1.10}
    m_{\alpha}(t)\leqslant C_{\gamma,\tau}(1+t)[\log(2+t)]^{2\tau+1}.
\end{equation}
For each fixed $\tau>1$, \eqref{1.9} holds for almost every $\alpha$ with some $\gamma>0$.
\end{remark}

\subsection{Background and related results}
The almost Mathieu operator describes a tight-binding electron on a square lattice subject to a uniform perpendicular magnetic field \cite{Harper,Hofstadter}. Taking the Fourier transform along one lattice direction leads to \eqref{1.1}, where $\alpha$ is the magnetic flux per plaquette in units of the flux quantum and $\lambda$ is the ratio of hopping amplitudes. Aubry duality \cite{AA} acts unitarily on the direct integral over phases \cite{GJLS97}, making $\lambda=1$ self-dual and critical.

The moment $m_{\alpha}(t)$ is the phase-averaged mean-square displacement of a wave packet initially supported at the origin. In the scaling $m_{\alpha}(t)=t^{2\beta+o(1)}$, the ballistic and diffusive exponents are $\beta=1$ and $\beta=1/2$, respectively. Theorem~\ref{t1.1} establishes the latter exponent at criticality, in agreement with the numerical studies \cite{GKP,HA}.

Fix a Diophantine frequency $\alpha$. In the subcritical regime $0<|\lambda|<1$, the spectrum is purely absolutely continuous for almost every phase \cite{Jit99}. Zhang and Zhao \cite{ZZ17} proved ballistic transport exponents for almost every phase, and Ge and Kachkovskiy \cite{GK23} proved ballistic lower bounds for every phase. Fatou's lemma together with the ballistic upper bound then gives phase-averaged transport exponents equal to $1$. In the supercritical regime $|\lambda|>1$, Anderson localization holds for almost every phase \cite{Jit99}, while phase-averaged exponential dynamical localization \cite{GYZ23,JK13} keeps the averaged second moment uniformly bounded, so both exponents vanish. At criticality ($\lambda=1$), the spectrum is purely singular continuous for every irrational $\alpha$ and every phase \cite{Jit21}.

Guarneri--Combes--Last theory \cite{Combes,Guarneri,Last96} gives lower bounds on time-averaged transport via spectral measures. For Roth-type frequencies ($\log q_{n+1}/\log q_{n}\to 1$), Bellissard, Guarneri, and Schulz-Baldes \cite{BGS} bound the phase- and time-averaged exponents for $0<p<1$ from below by the generalized dimensions of order $1-p$ of the density of states. Monotonicity in $p$ extends these bounds to the second moment.

For Lebesgue-almost every frequency, Qu and Wang \cite[Theorem~1.1]{QW26} proved a uniform positive lower bound on the Hausdorff dimension of the critical spectrum. Their endpoint spectral measure estimate, combined with the Weyl rotation, also gives a positive lower Abel transport exponent for the phase-averaged second moment.

For each fixed phase, Last \cite{Last96} constructed a Liouville frequency with nearly ballistic Cesàro-averaged second moment along a subsequence of times. Jitomirskaya and Zhang \cite{JZ} showed that if $\beta(\alpha)=\limsup_{n\to\infty}(\log q_{n+1})/q_{n}>0$, then at criticality the upper Abel transport exponent equals $1$ for every phase and every positive moment order. At criticality the Lyapunov exponent is continuous and vanishes on the spectrum \cite{BJ02}. For $\beta(\alpha)>0$, Haeming \cite[Theorem~1.1]{Haeming} therefore gives, for every $\varepsilon>0$, a sequence $T_{k}\to\infty$ along which the Abel second moment is at least $T_{k}^{2-\varepsilon}$ for all phases. Integrating over the phase and using the ballistic upper bound gives upper Abel exponent $1$ for the phase average. Thus Theorem~\ref{t1.1} cannot hold for all irrational frequencies.

\subsection{Outline of the proof}
In Section~\ref{s2} we pass from the critical almost Mathieu family $H_{\alpha}=(H_{\alpha,\theta})$ to the signed-sine Jacobi family $J=(J_{x})$ of \eqref{2.1}, with off-diagonal coefficients $b_{n}(x)=2\sin\bigl(\pi(x+n\alpha)\bigr)$ \cite{BJK}. Using the fourfold rotation of Bellissard, Guarneri, and Schulz-Baldes \cite{BGS}, we show in Lemma~\ref{l2.1} that the phase-averaged second moments satisfy
\begin{equation*}
    M_{J}(t):=\frac{1}{2}\int_{0}^{2}\sum_{n\in\mathbb{Z}}n^{2}\bigl|\langle\delta_{n},e^{-itJ_{x}}\delta_{0}\rangle\bigr|^{2}\,\mathrm{d}x=2m_{\alpha}(t).
\end{equation*}
It then suffices to determine the growth of $M_{J}(t)$. For bounded covariant families we write, as in \eqref{2.13}--\eqref{2.14},
\begin{equation*}
    \tau(B)=\frac{1}{2}\int_{0}^{2}\langle\delta_{0},B_{x}\delta_{0}\rangle\,\mathrm{d}x,\qquad
    \langle A,B\rangle_{2}=\tau(A^{*}B),\qquad \|B\|_{p}^{p}=\tau(|B|^{p}),\quad p=1,2.
\end{equation*}

For each convergent $p/q$ of $\alpha$, we obtain the truncated operator $J_{x}^{(q)}$ from $J_{x}$ by setting $b_{n}(x)$ to zero whenever
\begin{equation*}
    \operatorname{dist}(x+n\alpha,\mathbb{Z})\leqslant 2/q.
\end{equation*}
In Section~\ref{s3} we approximate $J_{x}$ by $J_{x}^{(q)}$ to obtain the upper bound in Theorem~\ref{t1.2}.

For the lower bound, we first study the Abel average
\begin{equation}\label{1.11}
    \mathcal{M}_{J}(T)=\frac{2}{T}\int_{0}^{\infty}e^{-2t/T}M_{J}(t)\,\mathrm{d}t.
\end{equation}
Our goal is to show that for each $\alpha\in\mathcal{F}$ and every $\varepsilon>0$,
\begin{equation}\label{1.12}
    \mathcal{M}_{J}(T)\geqslant T^{1-\varepsilon}\qquad\text{for all sufficiently large }T.
\end{equation}
Following Schulz-Baldes and Bellissard \cite{SBB98}, we express the Abel average through the current resolvent. In Section~\ref{s4} we define the current $j=-i[J,X]/\sqrt{2}$, where $X\delta_{n}=n\delta_{n}$, and the Liouvillian $\mathcal{L}_{\alpha}B=[J,B]$. We integrate the current in Lemma~\ref{l4.1} and apply the spectral theorem in Lemma~\ref{l4.2} to obtain
\begin{equation}\label{1.13}
    G_{\alpha}(\eta):=\bigl\langle j,(\mathcal{L}_{\alpha}^{2}+\eta^{2}I)^{-1}j\bigr\rangle_{2},\qquad \mathcal{M}_{J}(T)=4G_{\alpha}(2/T).
\end{equation}
Cauchy--Schwarz gives the variational formula \eqref{4.6}. By density, we may write it as
\begin{equation}\label{1.14}
    G_{\alpha}(\eta)=\sup_{B\neq 0}\frac{|\tau(jB)|^{2}}{\|[J,B]\|_{2}^{2}+\eta^{2}\|B\|_{2}^{2}},\qquad \eta>0,
\end{equation}
where $B$ ranges over nonzero bounded covariant families. This variational formula is a resolvent analogue of the Mazur bound \cite{Mazur69} and the Suzuki equality \cite{Suzuki71} (see also \cite{DKS21}). At $\eta=1/T$ we seek a test family with $|\tau(jB)|\geqslant c>0$ and denominator at most $T^{-1+o(1)}$.

In Section~\ref{s5} we construct such test families from finite Jacobi matrices, following Prosen's use of almost-conserved observables \cite{Prosen14}. Fix a convergent $p/q=p_{n}/q_{n}$ with $q\geqslant 2$. Since $b_{0}(0)=0$, we can restrict $J_{0}$ to the right half-line. Denote this restriction by $J_{+}$ and its leading $q\times q$ block by $J_{q}$. Let $x_{i}$ and $u_{i}$ be the eigenvalues and normalized eigenvectors of $J_{q}$. The recurrence determines $u_{i}$ from its first entry, so the endpoint weights $\sigma_{i}=|u_{i}(0)|^{2}$ are positive.

The Lagrange polynomials $\ell_{i}$ in \eqref{5.1} satisfy $\ell_{i}(x_{k})=\delta_{ik}$ and $\ell_{i}(J_{q})=u_{i}u_{i}^{*}$. Set $L_{i}=\ell_{i}(J)$ on the full family. For a probability vector $\rho$, define as in \eqref{5.2}
\begin{equation*}
    \Phi_{\rho}(C)=q\sum_{i=1}^{q}\frac{\rho_{i}}{\sigma_{i}}L_{i}CL_{i},\qquad A_{\rho}=\Phi_{\rho}(j).
\end{equation*}
\begin{samepage}%
For a suitable absolute constant $c_{*}>0$, set
\begin{equation*}
    C_{\rho}=A_{\rho}(A_{\rho}^{2}+c_{*}^{2}I)^{-1/2},\qquad B_{\rho}=\Phi_{\rho}(C_{\rho})
\end{equation*}
\end{samepage}%
as in \eqref{5.3}. By Lemma~\ref{l5.1}, $\tau(jB_{\rho})\geqslant c_{*}$ for every probability vector $\rho$. In Proposition~\ref{p5.3} we substitute $B=B_{\rho}$ into \eqref{1.14} and use \eqref{5.14}--\eqref{5.15} to estimate the norms of $B_{\rho}$ and $[J,B_{\rho}]$ in the denominator. Under \eqref{5.13}, optimizing over $\rho$ gives
\begin{equation}\label{1.15}
    G_{\alpha}(\eta)\geqslant\frac{q}{\mathfrak{D}_{q}}\sum_{i=1}^{q}\frac{\sigma_{i}^{2}}{\sigma_{i}^{2}+(\eta q)^{2}},\qquad
    \mathfrak{D}_{q}=\max\biggl\{1,\frac{g_{q}}{c_{*}^{2}}\max\biggl\{\frac{4R_{q}^{2}}{m_{q}^{2}},K_{q}\biggr\}\biggr\}.
\end{equation}

The constants $g_{q},K_{q},R_{q},m_{q}$ come from \eqref{5.13} in Lemma~\ref{l5.2}, which we prove in Section~\ref{s6}. For each polynomial $h$ of degree less than $q$, we compute $h(J_{x})\delta_{j}$ and $h(J_{q})\delta_{j}$ for $0\leqslant j<q$. We compare these vectors at $x=0$ as in \eqref{6.28} and use phase sampling to obtain the two-sided estimate \eqref{6.6},
\begin{equation*}
    (1-\epsilon_{q})\|h(J)\|_{2}\leqslant q^{-1/2}\|h(J_{q})\|_{\mathrm{HS}}\leqslant(1+\epsilon_{q})\|h(J)\|_{2}.
\end{equation*}
This requires $a_{n+1}\geqslant C_{0}\log(2+\max_{1\leqslant k\leqslant n}a_{k})$ and $\epsilon_{q}<1$, with $\epsilon_{q}$ given by \eqref{6.5}.

In Section~\ref{s7} we prove that $\mathcal{F}$ has full Lebesgue measure (Proposition~\ref{p7.1}). For $\alpha\in\mathcal{F}$, choose $Q_{j}=q_{n_{j}}$ as in \eqref{1.5}, so $a_{n_{j}+1}\geqslant n_{j}/\sqrt{\log(n_{j}+2)}$ and $\log Q_{j+1}/\log Q_{j}\to 1$. The proof of Proposition~\ref{p8.1} verifies that the estimates of Section~\ref{s6} apply after discarding finitely many terms, with $\epsilon_{Q_{j}}\to 0$ and $\mathfrak{D}_{Q_{j}}=Q_{j}^{o(1)}$.

In Section~\ref{s8} we choose $N$ so that $Q_{N-1}<4T\leqslant Q_{N}$ and compare the bounds in \eqref{1.15} at $\eta=1/T$ for $q=Q_{1},\ldots,Q_{N}$. For every $\varepsilon>0$ and all sufficiently large $T$, the strongest of these bounds yields the estimate \eqref{8.9},
\begin{equation*}
    G_{\alpha}(1/T)\geqslant c_{\varepsilon}\frac{T^{1-\varepsilon}}{\log T}.
\end{equation*}
Applying this estimate at $T/2$ with $\varepsilon/2$ and using \eqref{1.13}, we obtain the lower bound \eqref{1.12} for the Abel average (Proposition~\ref{p8.1}).

In Section~\ref{s9} we combine \eqref{1.12} with the upper bound \eqref{3.5} to obtain $\mathcal{M}_{J}(T)=T^{1+o(1)}$. We then use Lemma~\ref{l9.1} to remove the time average and Lemma~\ref{l2.1} to conclude that $m_{\alpha}(t)=t^{1+o(1)}$, proving Theorem~\ref{t1.1}.

\section{The Jacobi representation and phase norms}\label{s2}
We relate the phase-averaged second moments of the almost Mathieu and signed-sine Jacobi families. We then introduce the phase norms used for Dirichlet decoupling in Section~\ref{s3} and for the variational argument in Section~\ref{s4}.

\subsection{Reduction to the signed-sine Jacobi family}
Fix an irrational $\alpha$. On $\mathbb{T}_{2}=\mathbb{R}/(2\mathbb{Z})$, consider the signed-sine Jacobi family
\begin{equation}\label{2.1}
    (J_{x}u)_{n}=b_{n}(x)u_{n-1}+b_{n+1}(x)u_{n+1},\qquad b_{n}(x)=2\sin\bigl(\pi(x+n\alpha)\bigr).
\end{equation}
Let $X\delta_{n}=n\delta_{n}$ be the position operator, with domain $D(X)=\{u\in\ell^{2}(\mathbb{Z}):\sum_{n}n^{2}|u_{n}|^{2}<\infty\}$, and let $S\delta_{n}=\delta_{n+1}$. In the chiral gauge of \cite{BJK}, set
\begin{equation}\label{2.2}
    D_{x}\delta_{n}=e^{\pi i(x+n\alpha)}\delta_{n},\qquad U_{x}=-iD_{x}S,\qquad V_{x}=iD_{x}^{-1}S.
\end{equation}
\begin{samepage}%
By \eqref{2.2},
\begin{equation*}
    U_{x}\delta_{n}=-ie^{\pi i(x+(n+1)\alpha)}\delta_{n+1},\qquad V_{x}\delta_{n}=ie^{-\pi i(x+(n+1)\alpha)}\delta_{n+1},
\end{equation*}
so $UV\delta_{n}=e^{\pi i\alpha}\delta_{n+2}$ and $VU\delta_{n}=e^{-\pi i\alpha}\delta_{n+2}$. Moreover, $(U_{x}+V_{x})\delta_{n}=b_{n+1}(x)\delta_{n+1}$. Adding the adjoint gives the backward term in \eqref{2.1}. Hence
\end{samepage}%
\begin{equation}\label{2.3}
    UV=e^{2\pi i\alpha}VU,\qquad J=U+U^{*}+V+V^{*}.
\end{equation}

\begin{lemma}\leavevmode\label{l2.1}%
For every $t\in\mathbb{R}$,
\begin{equation}\label{2.4}
    M_{J}(t):=\frac{1}{2}\int_{0}^{2}\sum_{n\in\mathbb{Z}}n^{2}\bigl|\langle\delta_{n},e^{-itJ_{x}}\delta_{0}\rangle\bigr|^{2}\,\mathrm{d}x=2m_{\alpha}(t),
\end{equation}
with $m_{\alpha}(t)$ given by \eqref{1.2}.
\end{lemma}
\begin{proof}
Set
\begin{equation*}
    \widehat{U}_{\theta}=S,\qquad \widehat{V}_{\theta}\delta_{n}=e^{-2\pi i(\theta+n\alpha)}\delta_{n},\qquad H_{\alpha,\theta}=\widehat{U}_{\theta}+\widehat{U}_{\theta}^{*}+\widehat{V}_{\theta}+\widehat{V}_{\theta}^{*},
\end{equation*}
so that $\widehat{U}\widehat{V}=e^{2\pi i\alpha}\widehat{V}\widehat{U}$. Define the Weyl monomials
\begin{equation}\label{2.5}
    W_{r,s}=e^{-\pi i\alpha rs}U^{r}V^{s},\qquad (r,s)\in\mathbb{Z}^{2},
\end{equation}
and analogously $\widehat{W}_{r,s}$ for $\widehat{U},\widehat{V}$.

For all integers $r,s,n$, iteration for positive powers and inversion for negative powers give
\begin{equation}\label{2.6}
    \begin{aligned}
        U_{x}^{r}\delta_{n}&=(-i)^{r}e^{\pi i\{rx+\alpha[rn+r(r+1)/2]\}}\delta_{n+r},\\
        V_{x}^{s}\delta_{n}&=i^{s}e^{-\pi i\{sx+\alpha[sn+s(s+1)/2]\}}\delta_{n+s}.
    \end{aligned}
\end{equation}
Substituting \eqref{2.6} into \eqref{2.5} gives
\begin{equation}\label{2.7}
    \begin{aligned}
        \widehat{W}_{r,s,\theta}\delta_{0}&=e^{-\pi i\alpha rs}e^{-2\pi is\theta}\delta_{r},\\
        W_{r,s,x}\delta_{0}&=\omega_{r,s}e^{\pi i(r-s)x}\delta_{r+s},\qquad |\omega_{r,s}|=1,
    \end{aligned}
\end{equation}
where
\begin{equation*}
    \omega_{r,s}=(-i)^{r}i^{s}\exp\biggl(\frac{\pi i\alpha}{2}\bigl[r(r+1)-s(s+1)\bigr]\biggr).
\end{equation*}
The two columns in \eqref{2.7} have respective pairs of site and Fourier indices $(r,-s)$ and $(r+s,r-s)$. Each pair determines $(r,s)$, so the Weyl coefficients are unique.

Both pairs of generators satisfy the commutation relation \eqref{2.3}. Reordering the words in the two powers therefore gives the same coefficients for each integer $k\geqslant 0$,
\begin{equation*}
    J^{k}=\sum_{r,s}b_{r,s}^{(k)}W_{r,s},\qquad H_{\alpha}^{k}=\sum_{r,s}b_{r,s}^{(k)}\widehat{W}_{r,s}.
\end{equation*}
Each of the $4^{k}$ words is a unimodular multiple of a monomial with $|r|+|s|\leqslant k$. Thus $\sum_{r,s}|b_{r,s}^{(k)}|\leqslant 4^{k}$. With
\begin{equation*}
    a_{r,s}(t)=\sum_{k=0}^{\infty}\frac{(-it)^{k}}{k!}b_{r,s}^{(k)},
\end{equation*}
we can rearrange the Taylor series to obtain
\begin{equation}\label{2.8}
    e^{-itJ}=\sum_{r,s}a_{r,s}(t)W_{r,s},\qquad e^{-itH_{\alpha}}=\sum_{r,s}a_{r,s}(t)\widehat{W}_{r,s}.
\end{equation}
Moreover,
\begin{equation}\label{2.9}
    \sum_{r,s}(1+|r|+|s|)^{2}|a_{r,s}(t)|\leqslant\sum_{k\geqslant 0}(1+k)^{2}\frac{(4|t|)^{k}}{k!}<\infty.
\end{equation}
Since each Weyl monomial is unitary, both series in \eqref{2.8} converge absolutely in operator norm, uniformly in the phase. Applying them to $\delta_{0}$ gives
\begin{equation*}
    e^{-itJ_{x}}\delta_{0}=\sum_{r,s}a_{r,s}(t)W_{r,s,x}\delta_{0},\qquad
    e^{-itH_{\alpha,\theta}}\delta_{0}=\sum_{r,s}a_{r,s}(t)\widehat{W}_{r,s,\theta}\delta_{0}.
\end{equation*}
By \eqref{2.7}, the terms at site $n$ satisfy $r=n$ for $H_{\alpha,\theta}$ and $r+s=n$ for $J_{x}$. Substituting the expansions into \eqref{1.2} and \eqref{2.4} gives
\begin{equation*}
    \begin{aligned}
        m_{\alpha}(t)&=\sum_{n\in\mathbb{Z}}n^{2}\int_{0}^{1}\biggl|\sum_{s}a_{n,s}(t)e^{-\pi i\alpha ns}e^{-2\pi is\theta}\biggr|^{2}\,\mathrm{d}\theta,\\
        M_{J}(t)&=\frac{1}{2}\sum_{n\in\mathbb{Z}}n^{2}\int_{0}^{2}\biggl|\sum_{r+s=n}a_{r,s}(t)\omega_{r,s}e^{\pi i(r-s)x}\biggr|^{2}\,\mathrm{d}x.
    \end{aligned}
\end{equation*}
For fixed $n$, the frequencies $-s$ in the first sum are distinct, as are the frequencies $r-s=2r-n$ in the second. Since $|\omega_{r,s}|=1$, Parseval's identity in $\theta$ and $x$ gives
\begin{equation}\label{2.10}
    m_{\alpha}(t)=\sum_{r,s}r^{2}|a_{r,s}(t)|^{2},\qquad M_{J}(t)=\sum_{r,s}(r+s)^{2}|a_{r,s}(t)|^{2}.
\end{equation}

The substitution $U\mapsto V$, $V\mapsto U^{*}$ preserves the commutation relation \eqref{2.3}. By uniqueness of the ordered expansion it defines a $*$-homomorphism on Weyl polynomials. Its fourth power is the identity, so it is an automorphism. This fourfold rotation \cite{BGS} acts by
\begin{equation}\label{2.11}
    \mathcal{R}W_{r,s}=W_{-s,r}.
\end{equation}
Since $\mathcal{R}J=J$, comparison of coefficients in $\mathcal{R}(J^{k})=J^{k}$ gives $b_{-s,r}^{(k)}=b_{r,s}^{(k)}$ for every $k$. Hence $a_{-s,r}(t)=a_{r,s}(t)$.

By \eqref{2.9}, $\sum_{r,s}(r^{2}+s^{2})|a_{r,s}(t)|^{2}<\infty$. Since $2|rs|\leqslant r^{2}+s^{2}$, all three sums below are absolutely convergent. Rotation exchanges $r^{2}$ and $s^{2}$ and changes $rs$ to $-rs$, giving
\begin{equation*}
    \sum_{r,s}r^{2}|a_{r,s}(t)|^{2}=\sum_{r,s}s^{2}|a_{r,s}(t)|^{2},\qquad \sum_{r,s}rs|a_{r,s}(t)|^{2}=0.
\end{equation*}
Expanding $(r+s)^{2}$ in \eqref{2.10} yields \eqref{2.4}.
\end{proof}

\subsection{Operator families and phase averages}
Equip $\mathbb{T}_{2}=\mathbb{R}/(2\mathbb{Z})$ with the probability measure $\mathrm{d}\mu_{2}(z)=\mathrm{d}z/2$. A bounded covariant family $B=(B_{z})$ on $\ell^{2}(\mathbb{Z})$ has measurable matrix entries and satisfies
\begin{equation}\label{2.12}
    \|B\|:=\operatorname*{ess\,sup}_{z\in\mathbb{T}_{2}}\|B_{z}\|<\infty,\qquad B_{z+\alpha}=S^{*}B_{z}S\quad\text{for almost every }z.
\end{equation}
We identify families that agree almost everywhere. For norm-continuous families, $\|B\|=\sup_{z}\|B_{z}\|$.

Fix a countable collection of such families. We exclude the phases where covariance or the norm bound fails for any of them. We also exclude all shifts of these phases by $n\alpha$, $n\in\mathbb{Z}$. Since shifts preserve measure and there are only countably many of them, the excluded set still has measure zero.

If $z$ remains, so does every $z+n\alpha$. We can therefore apply \eqref{2.12} repeatedly to obtain, for each family $B$ in the collection,
\begin{equation*}
    B_{z+n\alpha}=S^{-n}B_{z}S^{n},\qquad \|B_{z+n\alpha}\|\leqslant\|B\|\qquad(n\in\mathbb{Z}).
\end{equation*}
Products (convergent entrywise by Cauchy--Schwarz) and adjoints preserve measurability, boundedness, and covariance. Uniform polynomial approximation extends this to continuous functional calculus of selfadjoint families and preserves norm continuity.

\begin{samepage}%
Define
\begin{equation}\label{2.13}
    \tau(B)=\int_{\mathbb{T}_{2}}\langle\delta_{0},B_{z}\delta_{0}\rangle\,\mathrm{d}\mu_{2}(z),\qquad
    \|B\|_{1}=\tau(|B|),\qquad \|B\|_{2}^{2}=\tau(B^{*}B),
\end{equation}
with $|B|_{z}=(B_{z}^{*}B_{z})^{1/2}$, and the inner product
\end{samepage}%
\begin{equation}\label{2.14}
    \langle A,B\rangle_{2}:=\tau(A^{*}B)=\int_{\mathbb{T}_{2}}\langle A_{z}\delta_{0},B_{z}\delta_{0}\rangle_{\ell^{2}}\,\mathrm{d}\mu_{2}(z).
\end{equation}

\begin{samepage}%
For the norm inequalities in the following lemma, see \cite{FackKosaki}.
\begin{lemma}\leavevmode\label{l2.2}%
For bounded measurable covariant families, $\tau$ is positive with $\tau(I)=1$ and
\begin{equation}\label{2.15}
    \tau(AB)=\tau(BA).
\end{equation}
Both $\|\cdot\|_{1}$ and $\|\cdot\|_{2}$ are norms, invariant under left or right multiplication by covariant unitary families, and satisfy
\begin{equation}\label{2.16}
    \|ABC\|_{r}\leqslant\|A\|\,\|B\|_{r}\,\|C\|,\qquad r=1,2,
\end{equation}
and
\begin{equation}\label{2.17}
    \|B\|_{2}^{2}\leqslant\|B\|\,\|B\|_{1}.
\end{equation}
\end{lemma}
\end{samepage}%

\section{The upper bound by Dirichlet decoupling}\label{s3}
To bound $M_{J}(t)$, we approximate $J_{x}$ by a direct sum of finite matrices. For each continued-fraction denominator $q$, we set $b_{n}(x)$ to zero whenever $\operatorname{dist}(x+n\alpha,\mathbb{Z})\leqslant 2/q$.

\begin{lemma}\leavevmode\label{l3.1}%
For bounded measurable covariant families of selfadjoint operators $K=(K_{x})$ and $K'=(K'_{x})$,
\begin{equation}\label{3.1}
    \|e^{-itK}-e^{-itK'}\|_{2}^{2}\leqslant 2|t|\,\|K-K'\|_{1}.
\end{equation}
\end{lemma}
\begin{proof}
For $t\geqslant 0$, Duhamel's formula gives
\begin{equation*}
    e^{-itK_{x}}-e^{-itK'_{x}}=-i\int_{0}^{t}e^{-i(t-s)K_{x}}(K_{x}-K'_{x})e^{-isK'_{x}}\,\mathrm{d}s.
\end{equation*}
The integral converges in the uniform family norm and hence in $\|\cdot\|_{1}$. Lemma~\ref{l2.2} gives $\|e^{-itK}-e^{-itK'}\|_{1}\leqslant t\|K-K'\|_{1}$. Since $\|e^{-itK}-e^{-itK'}\|\leqslant 2$, \eqref{2.17} gives \eqref{3.1}. For $t<0$, the propagator difference is the adjoint of that at $-t$, and $\|\cdot\|_{2}$ is adjoint-invariant by \eqref{2.15}.
\end{proof}

Set
\begin{equation*}
    P(r,t)=\frac{1}{2}\int_{0}^{2}\sum_{|n|>r}\bigl|\langle\delta_{n},e^{-itJ_{x}}\delta_{0}\rangle\bigr|^{2}\,\mathrm{d}x.
\end{equation*}

\begin{lemma}\leavevmode\label{l3.2}%
For every continued-fraction denominator $q$ and $|t|\geqslant 1$,
\begin{equation}\label{3.2}
    P(r,t)\leqslant\min\{1,C|t|/q^{2}\},\qquad r\geqslant q.
\end{equation}
\end{lemma}
\begin{proof}
Unitarity and Tonelli's theorem give $P(r,t)\leqslant 1$. Taking $C\geqslant 16$ covers $q\leqslant 4$, so we assume $q\geqslant 5$. Let
\begin{equation*}
    E_{q}=\{x\in\mathbb{T}_{2}:\operatorname{dist}(x,\mathbb{Z})\leqslant 2/q\}.
\end{equation*}
Let $p/q$ be the corresponding convergent. For any $y$, the points $y+jp/q$ ($0\leqslant j<q$) are spaced by $1/q$ modulo $1$. Since $|\alpha-p/q|<q^{-2}$ \cite{Khinchin}, some $j$ satisfies $\operatorname{dist}(y+j\alpha,\mathbb{Z})<3/(2q)$. Thus every $q$ consecutive orbit points meet $E_{q}$.

We obtain $J_{x}^{(q)}$ from $J_{x}$ by setting $b_{n}(x)$ to zero whenever $x+n\alpha\in E_{q}$. For two successive indices $n<m$ with $x+n\alpha,x+m\alpha\in E_{q}$, the sites $n,\ldots,m-1$ form a block of size $m-n\leqslant q$. In particular, the block containing $0$ lies in $\{-q+1,\ldots,q-1\}$, and so does the support of $e^{-itJ_{x}^{(q)}}\delta_{0}$.

The family $J^{(q)}$ is measurable, selfadjoint, covariant, and bounded by $4$. With $f_{q}(x)=2\sin(\pi x)\mathbf{1}_{E_{q}}(x)$ and $G_{x}\delta_{n}=f_{q}(x+n\alpha)\delta_{n}$, we have $J-J^{(q)}=GS+S^{*}G$. Since $|G_{x}|$ is diagonal, $\|G\|_{1}=\frac{1}{2}\int_{0}^{2}|f_{q}(x)|\,\mathrm{d}x$. Lemma~\ref{l2.2} and $|\sin(\pi x)|\leqslant\pi\operatorname{dist}(x,\mathbb{Z})$ give
\begin{equation}\label{3.3}
    \|J-J^{(q)}\|_{1}\leqslant 2\|G\|_{1}=\int_{0}^{2}|f_{q}(x)|\,\mathrm{d}x\leqslant\frac{16\pi}{q^{2}}.
\end{equation}
For $r\geqslant q$, $e^{-itJ_{x}^{(q)}}\delta_{0}$ vanishes outside $[-r,r]$. Hence Lemma~\ref{l3.1} and \eqref{3.3} give
\begin{equation*}
    P(r,t)\leqslant\|e^{-itJ}-e^{-itJ^{(q)}}\|_{2}^{2}\leqslant 32\pi|t|/q^{2},\qquad r\geqslant q.\qedhere
\end{equation*}
\end{proof}

\begin{proof}[Proof of Theorem~\ref{t1.2}]
Since $J_{x}$ is tridiagonal with $\|J_{x}\|\leqslant 4$, writing $m=|n|$ gives
\begin{equation*}
    |\langle\delta_{n},e^{-itJ_{x}}\delta_{0}\rangle|
    \leqslant\sum_{\ell\geqslant m}\frac{(4|t|)^{\ell}}{\ell!}
    \leqslant\frac{(4|t|)^{m}}{m!}e^{4|t|}\leqslant e^{4(e+1)|t|-m}.
\end{equation*}
Fixing $v>8(e+1)$ and summing the geometric tail gives, for $|t|\geqslant 1$,
\begin{equation}\label{3.4}
    \sup_{x}\sum_{|n|>v|t|}n^{2}|\langle\delta_{n},e^{-itJ_{x}}\delta_{0}\rangle|^{2}\leqslant Ce^{-c|t|}.
\end{equation}
Since $n^{2}=2\int_{0}^{\infty}r\mathbf{1}_{\{r<|n|\}}\,\mathrm{d}r$, Tonelli's theorem gives $M_{J}(t)=2\int_{0}^{\infty}rP(r,t)\,\mathrm{d}r$. For $t\geqslant 2$, the contribution of $[0,1]$ is at most $1$, and by \eqref{3.4} the contribution of $(vt,\infty)$ is
\begin{equation*}
    \frac{1}{2}\int_{0}^{2}\sum_{|n|>vt}(n^{2}-v^{2}t^{2})|\langle\delta_{n},e^{-itJ_{x}}\delta_{0}\rangle|^{2}\,\mathrm{d}x\leqslant Ce^{-ct}.
\end{equation*}
Partition $[1,\infty)$ into intervals $[q_{n},q_{n+1})$, skipping the empty interval if $q_{0}=q_{1}=1$. By \eqref{3.2} in Lemma~\ref{l3.2}, for each $q_{n}<vt$,
\begin{equation*}
    2\int_{q_{n}}^{\min(q_{n+1},vt)}rP(r,t)\,\mathrm{d}r\leqslant
    \frac{Ct}{q_{n}^{2}}(q_{n+1}^{2}-q_{n}^{2})\leqslant Ct\biggl(\frac{q_{n+1}}{q_{n}}\biggr)^{2}.
\end{equation*}
Summing these bounds gives
\begin{equation}\label{3.5}
    M_{J}(t)\leqslant Ct\Biggl(1+\sum_{q_{n}\leqslant vt}\biggl(\frac{q_{n+1}}{q_{n}}\biggr)^{2}\Biggr),\qquad t\geqslant 2.
\end{equation}
Lemma~\ref{l2.1} gives $m_{\alpha}(t)=\frac{1}{2}M_{J}(t)$, proving \eqref{1.8}.
\end{proof}

\paragraph{The strong Diophantine bound.}
By \eqref{1.9} and $\|q_{n}\alpha\|_{\mathbb{T}}<1/q_{n+1}$,
\begin{equation*}
    \frac{q_{n+1}}{q_{n}}\leqslant\gamma^{-1}[\log(2q_{n})]^{\tau}.
\end{equation*}
Since $q_{n+2}\geqslant 2q_{n}$, the sum in \eqref{3.5} has $O(\log(2+t))$ terms. Each squared ratio is bounded by $C_{\gamma,\tau}[\log(2+t)]^{2\tau}$ for $q_{n}\leqslant vt$. It follows that for all sufficiently large $t$,
\begin{equation}\label{3.6}
    M_{J}(t)\leqslant C_{\gamma,\tau}(1+t)[\log(2+t)]^{2\tau+1}.
\end{equation}
By Lemma~\ref{l2.1}, \eqref{3.6} gives \eqref{1.10} in Remark~\ref{r1.3}. For fixed $\tau>1$, the sets $\{\alpha:\|k\alpha\|_{\mathbb{T}}<1/(k[\log(2k)]^{\tau})\}$ have summable measures for $k\geqslant 1$. Borel--Cantelli gives \eqref{1.9} for almost every irrational $\alpha$, with $\gamma>0$ chosen to cover the finitely many exceptions.

\section{A variational formulation of the lower bound}\label{s4}
We express the phase-averaged second moment of the Jacobi family \eqref{2.1} through the time integral of its position current. The variational formula for the current resolvent then reduces the lower bound to finding test operators with a nonzero current pairing and a controlled commutator with $J$.

\subsection{The Jacobi current and its resolvent}
Let $\mathcal{K}_{\alpha}$ be the completion of the bounded covariant families on $\mathbb{T}_{2}$ under \eqref{2.14}. The map $B\mapsto[x\mapsto B_{x}\delta_{0}]$ identifies $\mathcal{K}_{\alpha}$ with the closure of these columns in $L^{2}(\mathbb{T}_{2},\mathrm{d}\mu_{2};\ell^{2}(\mathbb{Z}))$.

For the position operator $X\delta_{n}=n\delta_{n}$, define the current $j=(j_{x})$ on $D(X)$ by
\begin{equation}\label{4.1}
    j_{x}=-\frac{i}{\sqrt{2}}[J_{x},X],\qquad (j_{x}u)_{n}=\frac{i}{\sqrt{2}}\bigl(b_{n}(x)u_{n-1}-b_{n+1}(x)u_{n+1}\bigr).
\end{equation}
It extends to a bounded selfadjoint covariant family with $\|j\|\leqslant 2\sqrt{2}$. In particular,
\begin{equation*}
    j_{x}\delta_{0}=\frac{i}{\sqrt{2}}\bigl(b_{1}(x)\delta_{1}-b_{0}(x)\delta_{-1}\bigr),\qquad
    \|j\|_{2}^{2}=\frac{1}{2}\int_{\mathbb{T}_{2}}\bigl(b_{1}(x)^{2}+b_{0}(x)^{2}\bigr)\,\mathrm{d}\mu_{2}(x)=2.
\end{equation*}

On $\mathcal{K}_{\alpha}$ we define the Liouvillian by $\mathcal{L}_{\alpha}B=[J,B]$ for bounded covariant families $B$. Since left and right multiplication by $J$ commute, exponentiation gives
\begin{equation}\label{4.2}
    e^{is\mathcal{L}_{\alpha}}B=e^{isJ}Be^{-isJ},\qquad j(s):=e^{isJ}je^{-isJ}.
\end{equation}
The group in \eqref{4.2} is unitary on $\mathcal{K}_{\alpha}$ and acts by isometries on the Banach space of bounded covariant families with the norm in \eqref{2.12}. By spectral mapping, $\mathcal{L}_{\alpha}$ has real spectrum on this space as well.

\begin{lemma}\leavevmode\label{l4.1}%
For every $t\geqslant 0$,
\begin{equation}\label{4.3}
    M_{J}(t)=2\biggl\|\int_{0}^{t}j(s)\,\mathrm{d}s\biggr\|_{2}^{2}
    =2\biggl\|\int_{0}^{t}e^{is\mathcal{L}_{\alpha}}j\,\mathrm{d}s\biggr\|_{2}^{2}.
\end{equation}
\end{lemma}
\begin{proof}
For each $x$, $e^{-itJ_{x}}$ is unitary on $\ell^{2}(\mathbb{Z})$ and preserves $D(X)$. Define $X(t)=(X_{x}(t))$ by
\begin{equation*}
    X_{x}(t)=e^{itJ_{x}}Xe^{-itJ_{x}}\colon D(X)\longrightarrow\ell^{2}(\mathbb{Z}).
\end{equation*}
Both $[X,e^{-itJ}]$ and $X(t)-X$ extend from $D(X)$ to bounded covariant families on $\ell^{2}(\mathbb{Z})$ and hence belong to $\mathcal{K}_{\alpha}$.

Since $X\delta_{0}=0$, we have $Xe^{-itJ}\delta_{0}=[X,e^{-itJ}]\delta_{0}$. By \eqref{2.4} and \eqref{2.14},
\begin{equation*}
    M_{J}(t)=\int_{\mathbb{T}_{2}}\|Xe^{-itJ_{x}}\delta_{0}\|_{\ell^{2}}^{2}\,\mathrm{d}\mu_{2}(x)=\|[X,e^{-itJ}]\|_{2}^{2}=\|X(t)-X\|_{2}^{2}.
\end{equation*}
The last equality follows from $e^{itJ}[X,e^{-itJ}]=X(t)-X$ and unitary invariance (Lemma~\ref{l2.2}). Differentiating on $D(X)$ and using \eqref{4.1} gives
\begin{equation*}
    \frac{\mathrm{d}}{\mathrm{d}t}X(t)=e^{itJ}i[J,X]e^{-itJ}=-\sqrt{2}e^{itJ}je^{-itJ}=-\sqrt{2}\,j(t).
\end{equation*}
Since $X(0)=X$, integration yields $X(t)-X=-\sqrt{2}\int_{0}^{t}j(s)\,\mathrm{d}s$, with the integral converging in the uniform family norm. Taking the squared phase norm and using \eqref{4.2} proves \eqref{4.3}.
\end{proof}

For $\eta>0$, define
\begin{equation}\label{4.4}
    G_{\alpha}(\eta):=\bigl\langle j,(\mathcal{L}_{\alpha}^{2}+\eta^{2}I)^{-1}j\bigr\rangle_{2},
\end{equation}
so $0<G_{\alpha}(\eta)\leqslant 2\eta^{-2}$. As in \cite{SBB98}, let $\nu_{\alpha}$ be the spectral measure of $\mathcal{L}_{\alpha}$ at $j$. Then $\nu_{\alpha}(\mathbb{R})=\|j\|_{2}^{2}=2$ and $\operatorname{supp}\nu_{\alpha}\subset[-8,8]$. By \eqref{4.4} and the spectral theorem \cite{Teschl},
\begin{equation}\label{4.5}
    G_{\alpha}(\eta)=\int_{\mathbb{R}}\frac{\mathrm{d}\nu_{\alpha}(\lambda)}{\lambda^{2}+\eta^{2}}.
\end{equation}
Set $A_{\eta}=\mathcal{L}_{\alpha}^{2}+\eta^{2}I\geqslant\eta^{2}I$. For every $B\in\mathcal{K}_{\alpha}$, Cauchy--Schwarz gives
\begin{equation*}
    \begin{aligned}
        |\langle j,B\rangle_{2}|^{2}&=\bigl|\langle A_{\eta}^{-1/2}j,A_{\eta}^{1/2}B\rangle_{2}\bigr|^{2}\\
        &\leqslant G_{\alpha}(\eta)\langle B,A_{\eta}B\rangle_{2}\\
        &=G_{\alpha}(\eta)(\|\mathcal{L}_{\alpha}B\|_{2}^{2}+\eta^{2}\|B\|_{2}^{2}).
    \end{aligned}
\end{equation*}
Equality holds for $B=A_{\eta}^{-1}j\neq 0$. Hence
\begin{equation}\label{4.6}
    G_{\alpha}(\eta)=\sup_{0\neq B\in\mathcal{K}_{\alpha}}\frac{|\langle j,B\rangle_{2}|^{2}}{\|\mathcal{L}_{\alpha}B\|_{2}^{2}+\eta^{2}\|B\|_{2}^{2}}.
\end{equation}

\subsection{The Abel average}
\begin{lemma}\leavevmode\label{l4.2}%
For every $T>0$,
\begin{equation}\label{4.7}
    \mathcal{M}_{J}(T)=4G_{\alpha}(2/T).
\end{equation}
In particular, $\mathcal{M}_{J}$ is nondecreasing.
\end{lemma}
\begin{proof}
For $t\geqslant 0$, Lemma~\ref{l4.1} and the spectral theorem give
\begin{equation}\label{4.8}
    \begin{aligned}
        M_{J}(t)&=2\biggl\|\int_{0}^{t}e^{is\mathcal{L}_{\alpha}}j\,\mathrm{d}s\biggr\|_{2}^{2}\\
        &=2\int_{\mathbb{R}}\biggl|\int_{0}^{t}e^{is\lambda}\,\mathrm{d}s\biggr|^{2}\,\mathrm{d}\nu_{\alpha}(\lambda)\\
        &=2\int_{\mathbb{R}}\biggl|\frac{e^{it\lambda}-1}{i\lambda}\biggr|^{2}\,\mathrm{d}\nu_{\alpha}(\lambda)\\
        &=4\int_{\mathbb{R}}\frac{1-\cos(t\lambda)}{\lambda^{2}}\,\mathrm{d}\nu_{\alpha}(\lambda).
    \end{aligned}
\end{equation}
At $\lambda=0$ the two quotients equal $t$ and $t^{2}/2$ by continuity. The bound $M_{J}(t)\leqslant 4t^{2}$ follows from $1-\cos(t\lambda)\leqslant t^{2}\lambda^{2}/2$ and $\nu_{\alpha}(\mathbb{R})=2$.

Put $a=2/T>0$. The nonnegative kernel permits Tonelli's theorem. The elementary Laplace transform gives
\begin{equation*}
    a\int_{0}^{\infty}e^{-at}\frac{1-\cos(t\lambda)}{\lambda^{2}}\,\mathrm{d}t
    =\frac{a}{\lambda^{2}}\biggl(\frac{1}{a}-\frac{a}{a^{2}+\lambda^{2}}\biggr)=\frac{1}{a^{2}+\lambda^{2}}\qquad(\lambda\neq 0).
\end{equation*}
The same formula holds at $\lambda=0$, since $a\int_{0}^{\infty}e^{-at}(t^{2}/2)\,\mathrm{d}t=1/a^{2}$. Therefore,
\begin{equation*}
    \begin{aligned}
        \mathcal{M}_{J}(T)&=4\int_{\mathbb{R}}\biggl(a\int_{0}^{\infty}e^{-at}\frac{1-\cos(t\lambda)}{\lambda^{2}}\,\mathrm{d}t\biggr)\,\mathrm{d}\nu_{\alpha}(\lambda)\\
        &=4\int_{\mathbb{R}}\frac{\mathrm{d}\nu_{\alpha}(\lambda)}{\lambda^{2}+(2/T)^{2}}=4G_{\alpha}(2/T).
    \end{aligned}
\end{equation*}
The last integral is nondecreasing in $T$.
\end{proof}

By \eqref{4.7}, it remains to bound $G_{\alpha}(\eta)$ from below. Section~\ref{s5} constructs the test operators and reduces the denominator estimates to four finite-scale bounds. Section~\ref{s6} establishes those bounds, and Section~\ref{s8} combines the tests across the scales selected in Section~\ref{s7}.

\section{Construction of the test operators}\label{s5}
We construct test operators for the variational formula \eqref{4.6}. The construction follows Prosen's use of almost-conserved observables to bound diffusion constants \cite{Prosen14}. For the resulting family, we establish a uniform current pairing and reduce the norm and commutator bounds to estimates on a finite Jacobi block.

\subsection{The test family}
Fix an irrational $\alpha$ and a convergent denominator $q\geqslant 2$. Since $b_{0}(0)=0$, $J_{0}$ preserves $\ell^{2}(\{0,1,\ldots\})$. Let $J_{+}$ be its restriction, $J_{q}$ the leading $q\times q$ block of $J_{+}$, and $P(E)=\det(EI-J_{q})$. Thus $J_{x}$ acts on $\ell^{2}(\mathbb{Z})$ and $J_{q}$ acts on $\mathbb{C}^{q}$.

Since $b_{1}(0),\ldots,b_{q-1}(0)$ are nonzero, the first entry determines each eigenvector of $J_{q}$. Thus its eigenvalues $x_{1}<\cdots<x_{q}$ are simple. Choose real unit eigenvectors $u_{i}$ with $u_{i}(0)>0$. Define
\begin{equation}\label{5.1}
    \sigma_{i}=u_{i}(0)^{2},\qquad P_{i}=P'(x_{i}),\qquad \ell_{i}(E)=\frac{P(E)}{(E-x_{i})P_{i}}.
\end{equation}
Then $\sigma_{i}>0$, $\sum_{i}\sigma_{i}=1$, $\ell_{i}(x_{k})=\delta_{ik}$ and $\ell_{i}(J_{q})=u_{i}u_{i}^{*}$.

Set $L_{i}=\ell_{i}(J)$. For a probability vector $\rho=(\rho_{1},\ldots,\rho_{q})$, define
\begin{equation}\label{5.2}
    \Phi_{\rho}(C)=q\sum_{i=1}^{q}\frac{\rho_{i}}{\sigma_{i}}L_{i}CL_{i},\qquad A_{\rho}=\Phi_{\rho}(j).
\end{equation}
For an absolute constant $c_{*}>0$ to be chosen below, set
\begin{equation}\label{5.3}
    \begin{aligned}
        C_{\rho}&=A_{\rho}(A_{\rho}^{2}+c_{*}^{2}I)^{-1/2},\\
        B_{\rho}&=\Phi_{\rho}(C_{\rho})=q\sum_{i=1}^{q}\frac{\rho_{i}}{\sigma_{i}}L_{i}C_{\rho}L_{i}.
    \end{aligned}
\end{equation}
The representation $\Phi_{\rho}(C)=\sum_{i}K_{i}CK_{i}^{*}$, with $K_{i}=(q\rho_{i}/\sigma_{i})^{1/2}L_{i}=K_{i}^{*}$, is a Kraus representation \cite{Kraus83}. Hence $\Phi_{\rho}$ is positive and preserves selfadjointness. The family $A_{\rho}$ is phase-continuous and covariant. Continuous functional calculus gives the same properties for $C_{\rho}$ and makes it a selfadjoint contraction. It follows that $B_{\rho}$ is a bounded selfadjoint phase-continuous covariant family. Cyclicity gives
\begin{equation}\label{5.4}
    \tau(j\Phi_{\rho}(C))=\tau(\Phi_{\rho}(j)C)=\tau(A_{\rho}C).
\end{equation}

\subsection{A uniform pairing estimate}
\begin{lemma}\leavevmode\label{l5.1}%
One can choose an absolute $c_{*}>0$ in \eqref{5.3} so that for all $\alpha,q,\rho$ as above,
\begin{equation}\label{5.5}
    \tau(|A_{\rho}|)\geqslant 2c_{*},
\end{equation}
and
\begin{equation}\label{5.6}
    \tau(jB_{\rho})\geqslant c_{*}.
\end{equation}
\end{lemma}

We first prove a lemma for later use.\nopagebreak
\begin{sampling}
Fix an integer $N\geqslant 1$. Suppose $z_{1},\ldots,z_{m}\in\mathbb{T}_{2}$ satisfy $\operatorname{dist}(z_{j}-z_{k},2\mathbb{Z})\geqslant 1/N$ for $j\neq k$. For every trigonometric polynomial $f(x)=\sum_{|k|\leqslant N}v_{k}e^{\pi ikx}$ with coefficients in a complex Banach space $E$,
\begin{equation*}
    \sum_{j=1}^{m}\|f(z_{j})\|_{E}\leqslant CN\int_{\mathbb{T}_{2}}\|f(y)\|_{E}\,\mathrm{d}\mu_{2}(y),
\end{equation*}
where $C$ is an absolute constant independent of $E$.
\end{sampling}
\begin{proof}
Set $V_{N}=2K_{2N}-K_{N}$ \cite{Katznelson}, where $K_{N}(x)=N^{-1}|\sum_{r=0}^{N-1}e^{\pi irx}|^{2}$ is the Fejér kernel for $\mathrm{d}\mu_{2}=\mathrm{d}x/2$. Since $\widehat{K}_{N}(k)=(1-|k|/N)_{+}$, we have $\widehat{V}_{N}(k)=1$ for $|k|\leqslant N$. Thus $f=V_{N}*f$. The geometric sum formula gives $|V_{N}(x)|\leqslant CN/(1+N^{2}\operatorname{dist}(x,2\mathbb{Z})^{2})$.

Each half-open arc of length $1/N$ contains at most one $z_{j}$. Thus for each $y\in\mathbb{T}_{2}$ and integer $k\geqslant 0$, at most two $z_{j}$ satisfy $k\leqslant N\operatorname{dist}(z_{j}-y,2\mathbb{Z})<k+1$. Hence
\begin{equation*}
    \sum_{j}|V_{N}(z_{j}-y)|\leqslant CN\sum_{k\geqslant 0}(1+k^{2})^{-1}\leqslant CN\qquad(y\in\mathbb{T}_{2}).
\end{equation*}
Taking norms in $f=V_{N}*f$ and summing gives
\begin{equation*}
    \sum_{j}\|f(z_{j})\|_{E}\leqslant\int_{\mathbb{T}_{2}}\biggl(\sum_{j}|V_{N}(z_{j}-y)|\biggr)\|f(y)\|_{E}\,\mathrm{d}\mu_{2}(y)
    \leqslant CN\int_{\mathbb{T}_{2}}\|f(y)\|_{E}\,\mathrm{d}\mu_{2}(y).\qedhere
\end{equation*}
\end{proof}

\begin{proof}[Proof of Lemma~\ref{l5.1}]
Since $b_{0}(0)=0$, both $J_{0}$ and $j_{0}$ preserve each half-line. Thus for $n<0\leqslant m$, $\langle\delta_{m},(L_{i}jL_{i})_{0}\delta_{n}\rangle=0$. To couple the two half-lines, we change only the middle factor. Set
\begin{equation*}
    Y_{x}=\frac{J_{x+1/2}}{\sqrt{2}},\qquad \widetilde{A}_{\rho}=\Phi_{\rho}(Y),\qquad
    \langle\delta_{0},Y_{0}\delta_{-1}\rangle=\frac{b_{0}(1/2)}{\sqrt{2}}=\sqrt{2}.
\end{equation*}
To justify this replacement, apply the inverse rotation in \eqref{2.11}, namely $(U,V)\mapsto(V^{*},U)$. It fixes $J=U+U^{*}+V+V^{*}$ and hence each $L_{i}$, while
\begin{equation*}
    j=\frac{i}{\sqrt{2}}(U+V-U^{*}-V^{*})\quad\longmapsto\quad
    \frac{i}{\sqrt{2}}(U-V-U^{*}+V^{*})=Y,
\end{equation*}
since $U_{x+1/2}=iU_{x}$ and $V_{x+1/2}=-iV_{x}$. The constant Weyl coefficient is unchanged, so \eqref{2.7} and \eqref{2.13} give $\tau(p(\widetilde{A}_{\rho}))=\tau(p(A_{\rho}))$ for every polynomial $p$. Uniform approximation of $|t|$ on an interval containing both spectra gives $\tau(|\widetilde{A}_{\rho}|)=\tau(|A_{\rho}|)$.

At $x=0$, $b_{0}(0)=0$ splits $J_{0}$ into $J_{+}$ on $\{0,1,\ldots\}$ and $-J_{+}$ on the other half-line under the reflection $n\mapsto-1-n$. On the right half-line, let $D\delta_{n}=(-1)^{n}\delta_{n}$, so $DJ_{+}D=-J_{+}$. Since $\deg\ell_{i}=q-1$ and reaching site $q$ from $0$ requires $q$ steps, $\ell_{i}(J_{+})\delta_{0}$ is obtained by appending zeros to $\ell_{i}(J_{q})\delta_{0}=\sqrt{\sigma_{i}}u_{i}$. Likewise, $\ell_{i}(-J_{+})\delta_{0}=D\ell_{i}(J_{+})\delta_{0}$.

Let $Q_{-}$ and $Q_{+}$ project onto $\{-q,\ldots,-1\}$ and $\{0,\ldots,q-1\}$, identifying their ranges by reflection. Since $(L_{i})_{0}$ preserves both half-lines, only the entry $(0,-1)$ of $Y_{0}$ contributes to $Q_{+}(L_{i})_{0}Y_{0}(L_{i})_{0}Q_{-}=\sqrt{2}\,\sigma_{i}u_{i}u_{i}^{*}D$, where $D$ is restricted to the first $q$ sites. With $O=(u_{1},\ldots,u_{q})$, we obtain
\begin{equation}\label{5.7}
    Q_{+}(\widetilde{A}_{\rho})_{0}Q_{-}=\sqrt{2}\,qO\operatorname{diag}(\rho_{1},\ldots,\rho_{q})O^{*}D.
\end{equation}
Write $\|B\|_{S_{1}}=\operatorname{Tr}|B|$ for the matrix trace norm. Since $O$ and $D$ are unitary and $\sum_{i}\rho_{i}=1$, \eqref{5.7} gives
\begin{equation}\label{5.8}
    \|Q_{+}(\widetilde{A}_{\rho})_{0}Q_{-}\|_{S_{1}}=\sqrt{2}\,q.
\end{equation}

For $I=\{-2q,\ldots,2q\}$ let $Q_{I}$ project onto $\ell^{2}(I)$ and set $F(x)=Q_{I}(\widetilde{A}_{\rho})_{x}Q_{I}$. The Fourier degrees of $(L_{i})_{x}$ and $Y_{x}$ in $e^{\pi ix}$ are at most $q-1$ and $1$, respectively, so $F$ has degree at most $2q-1$. By covariance, $F(j\alpha)$ is unitarily equivalent to the compression of $(\widetilde{A}_{\rho})_{0}$ to $I+j$. For $0\leqslant j<q$, this interval contains $\{-q,\ldots,q-1\}$. Since compression cannot increase the trace norm, \eqref{5.8} gives
\begin{equation}\label{5.9}
    \|F(j\alpha)\|_{S_{1}}\geqslant\sqrt{2}\,q\qquad(0\leqslant j<q).
\end{equation}
Let $q'$ be the preceding convergent denominator. Then, for $1\leqslant r<q$,
\begin{equation}\label{5.10}
    \operatorname{dist}(r\alpha,2\mathbb{Z})\geqslant\|r\alpha\|_{\mathbb{T}}\geqslant\|q'\alpha\|_{\mathbb{T}}>\frac{1}{q+q'}>\frac{1}{2q}.
\end{equation}
By \eqref{5.10}, the points $j\alpha$, $0\leqslant j<q$, are $1/(2q)$-separated on $\mathbb{T}_{2}$. Applying the preceding lemma to $F$ with $N=2q$ and the trace norm gives
\begin{equation}\label{5.11}
    \sum_{j=0}^{q-1}\|F(j\alpha)\|_{S_{1}}\leqslant\frac{Cq}{2}\int_{0}^{2}\|F(x)\|_{S_{1}}\,\mathrm{d}x.
\end{equation}
For selfadjoint $A$ and a finite-rank projection $Q$, $\|QAQ\|_{S_{1}}\leqslant\operatorname{Tr}(Q|A|Q)$ by decomposing $A$ into its positive and negative parts. Covariance of $|\widetilde{A}_{\rho}|$ makes the phase integral of each diagonal entry equal to $\tau(|\widetilde{A}_{\rho}|)$. Therefore
\begin{equation}\label{5.12}
    \frac{1}{2}\int_{0}^{2}\|F(x)\|_{S_{1}}\,\mathrm{d}x
    \leqslant\sum_{n\in I}\frac{1}{2}\int_{0}^{2}\langle\delta_{n},|(\widetilde{A}_{\rho})_{x}|\delta_{n}\rangle\,\mathrm{d}x
    =(4q+1)\tau(|\widetilde{A}_{\rho}|).
\end{equation}
Combining \eqref{5.9}, \eqref{5.11}, and \eqref{5.12} yields $\sqrt{2}\,q^{2}\leqslant Cq(4q+1)\tau(|\widetilde{A}_{\rho}|)$. Since $\tau(|\widetilde{A}_{\rho}|)=\tau(|A_{\rho}|)$, this proves \eqref{5.5} for an absolute $c_{*}>0$.\nopagebreak

For $C_{\rho}$ in \eqref{5.3}, the scalar inequality $0\leqslant t-t^{2}/\sqrt{t^{2}+c_{*}^{2}}\leqslant c_{*}$ for $t\geqslant 0$ gives $0\leqslant |A_{\rho}|-A_{\rho}C_{\rho}\leqslant c_{*}I$. Positivity of $\tau$, $\tau(I)=1$, and \eqref{5.4} now imply
\begin{equation*}
    \tau(jB_{\rho})=\tau(A_{\rho}C_{\rho})\geqslant\tau(|A_{\rho}|)-c_{*}\geqslant c_{*}.\qedhere
\end{equation*}
\end{proof}

\subsection{Norm and commutator bounds}
Let $p/q=p_{n}/q_{n}$ be a convergent of an irrational $\alpha$ with $q\geqslant 2$. Set $a=a_{n+1}$ and $A=\max_{1\leqslant j\leqslant n}a_{j}$. For $C_{1}>0$, define
\begin{equation*}
    \epsilon_{q}=C_{1}\biggl(\frac{1}{a}+\frac{\log(2q)}{a^{2}}(2q)^{C_{1}/a}\biggr),\quad
    R_{q}=\biggl(2+C_{1}\frac{\log(2q)}{a}(2q)^{C_{1}/a}\biggr)^{2},\quad
    m_{q}=\frac{(2q)^{-C_{1}/a}}{C_{1}(1+\log(2q)/a)^{2}}.
\end{equation*}
For $\epsilon_{q}<1$, set $g_{q}=(1-\epsilon_{q})^{-2}$ and $K_{q}=3e^{2\pi/a}g_{q}$.

\begin{lemma}\leavevmode\label{l5.2}%
There are absolute constants $C_{0},C_{1}>0$ such that, whenever $a\geqslant C_{0}\log(A+2)$ and $\epsilon_{q}<1$, the following bounds hold for every polynomial $h$ of degree less than $q$,
\begin{equation}\label{5.13}
    \begin{gathered}
        \frac{1}{q(1+\epsilon_{q})^{2}}\sum_{i=1}^{q}|h(x_{i})|^{2}\leqslant\|h(J)\|_{2}^{2}
        \leqslant\frac{g_{q}}{q}\sum_{i=1}^{q}|h(x_{i})|^{2},\\
        \biggl\|\sum_{i=1}^{q}L_{i}^{2}\biggr\|\leqslant K_{q},\qquad \|P(J)\|\leqslant R_{q},\qquad
        |P_{i}|\sigma_{i}\geqslant m_{q}q\quad(1\leqslant i\leqslant q).
    \end{gathered}
\end{equation}
The bounds on $\|P(J)\|$ and $|P_{i}|\sigma_{i}$ only require $a\geqslant C_{0}\log(A+2)$.
\end{lemma}

We prove Lemma~\ref{l5.2} in Section~\ref{s6}. Set $\Delta_{q}=\max\{4R_{q}^{2}/m_{q}^{2},K_{q}\}$.

\begin{proposition}\leavevmode\label{p5.3}%
Assume \eqref{5.13}. For every selfadjoint covariant contraction $C$ and probability vector $\rho$, $B=\Phi_{\rho}(C)$ satisfies
\begin{equation}\label{5.14}
    \|B\|_{2}^{2}\leqslant K_{q}g_{q}q\sum_{i=1}^{q}\frac{\rho_{i}^{2}}{\sigma_{i}^{2}}
\end{equation}
and
\begin{equation}\label{5.15}
    \|[J,B]\|_{2}^{2}\leqslant 4g_{q}R_{q}^{2}q\sum_{i=1}^{q}\frac{\rho_{i}^{2}}{P_{i}^{2}\sigma_{i}^{2}}
    \leqslant\frac{4g_{q}R_{q}^{2}}{m_{q}^{2}q}\sum_{i=1}^{q}\rho_{i}^{2}.
\end{equation}
For every $\eta>0$,
\begin{equation}\label{5.16}
    G_{\alpha}(\eta)\geqslant\frac{c_{*}^{2}}{g_{q}q}\sum_{i=1}^{q}\frac{P_{i}^{2}\sigma_{i}^{2}}{4R_{q}^{2}+\eta^{2}K_{q}P_{i}^{2}}
    \geqslant\frac{c_{*}^{2}q}{g_{q}\Delta_{q}}\sum_{i=1}^{q}\frac{\sigma_{i}^{2}}{\sigma_{i}^{2}+(\eta q)^{2}}.
\end{equation}
\end{proposition}
\begin{proof}
Write $B=RZ$ with row operator $R=(L_{1},\ldots,L_{q})$ and column operator $Z=(q\rho_{i}CL_{i}/\sigma_{i})_{i}$. Since $RR^{*}=\sum_{i}L_{i}^{2}\leqslant K_{q}I$ and $C^{2}\leqslant I$, we have $B^{*}B\leqslant K_{q}Z^{*}Z\leqslant K_{q}q^{2}\sum_{i}(\rho_{i}^{2}/\sigma_{i}^{2})L_{i}^{2}$. Applying \eqref{5.13} to $\ell_{i}$ gives $\|L_{i}\|_{2}^{2}\leqslant g_{q}/q$, so taking the trace proves \eqref{5.14}.

Let $h$ be the polynomial of degree below $q$ with $h(x_{i})=\rho_{i}/(P_{i}\sigma_{i})$. The identities $(J-x_{i}I)L_{i}=L_{i}(J-x_{i}I)=P(J)/P_{i}$ and $\sum_{i}h(x_{i})L_{i}=h(J)$ give
\begin{equation}\label{5.17}
    [J,B]=q\bigl(P(J)Ch(J)-h(J)CP(J)\bigr).
\end{equation}
By \eqref{2.16} and \eqref{5.17}, $\|[J,B]\|_{2}\leqslant 2qR_{q}\|h(J)\|_{2}$. Since $\|h(J)\|_{2}^{2}\leqslant(g_{q}/q)\sum_{i}\rho_{i}^{2}/(P_{i}^{2}\sigma_{i}^{2})$ by \eqref{5.13}, squaring the commutator bound and using $|P_{i}|\sigma_{i}\geqslant m_{q}q$ proves \eqref{5.15}.

Taking $C=C_{\rho}$ gives $B=B_{\rho}$. Applying \eqref{4.6} to $B_{\rho}$ and using \eqref{5.6} and \eqref{5.14}--\eqref{5.15}, we obtain
\begin{equation*}
    G_{\alpha}(\eta)\geqslant\frac{c_{*}^{2}}{g_{q}q\sum_{i}\gamma_{i}\rho_{i}^{2}},\qquad
    \gamma_{i}=\frac{4R_{q}^{2}}{P_{i}^{2}\sigma_{i}^{2}}+\frac{\eta^{2}K_{q}}{\sigma_{i}^{2}}>0.
\end{equation*}
The pairing bound is uniform in $\rho$. By Cauchy--Schwarz,
\begin{equation*}
    \min_{\rho}\sum_{i}\gamma_{i}\rho_{i}^{2}=\biggl(\sum_{i}\gamma_{i}^{-1}\biggr)^{-1},\qquad
    \rho_{i}=\frac{\gamma_{i}^{-1}}{\sum_{k}\gamma_{k}^{-1}}\quad\text{at the minimum}.
\end{equation*}
This proves the first bound in \eqref{5.16}. The second follows from $\gamma_{i}\leqslant(\Delta_{q}/q^{2})(1+(\eta q)^{2}/\sigma_{i}^{2})$.
\end{proof}

\section{Proof of Lemma~\ref{l5.2}}\label{s6}
\begingroup
\setlength{\abovedisplayskip}{11pt plus 5pt minus 4pt}
\setlength{\belowdisplayskip}{11pt plus 5pt minus 4pt}
\setlength{\abovedisplayshortskip}{4pt plus 3pt minus 2pt}
\setlength{\belowdisplayshortskip}{7pt plus 4pt minus 3pt}
We prove the four bounds in \eqref{5.13} in order. Sections~\ref{s6.1} and \ref{s6.2} require $\epsilon_{q}<1$. Sections~\ref{s6.3} and \ref{s6.4} only require \eqref{6.2}. Here $C$ denotes a varying absolute constant. We choose $C_{1}$ in Lemma~\ref{l5.2} large enough for all four bounds.

Let $p/q=p_{n}/q_{n}$ be a convergent of the irrational frequency $\alpha$, with $q\geqslant 2$. As in Lemma~\ref{l5.2}, put $a=a_{n+1}$ and $A=\max_{1\leqslant j\leqslant n}a_{j}$. The convergent estimate \cite{Khinchin} gives
\begin{equation}\label{6.1}
    \biggl|\alpha-\frac{p}{q}\biggr|<\frac{1}{aq^{2}}.
\end{equation}
Throughout this section we assume
\begin{equation}\label{6.2}
    a\geqslant C_{0}\log(A+2)
\end{equation}
for a sufficiently large absolute constant $C_{0}$. As in \eqref{2.1}, $b_{n}(x)=2\sin\bigl(\pi(x+n\alpha)\bigr)$. Write $b_{n}=b_{n}(0)=2\sin(\pi n\alpha)$ and take empty products to be $1$. The monic polynomials defined by
\begin{equation}\label{6.3}
    \pi_{0}(E)=1,\qquad \pi_{1}(E)=E,\qquad \pi_{m+1}(E)=E\pi_{m}(E)-b_{m}^{2}\pi_{m-1}(E)
\end{equation}
satisfy $\pi_{m}(J_{+})\delta_{0}=\bigl(\prod_{s=1}^{m}b_{s}\bigr)\delta_{m}$ by induction. The tridiagonal determinant obeys the same recurrence, so $\pi_{q}=P$.

\subsection{Two-sided estimate for \texorpdfstring{$\|h(J)\|_{2}^{2}$}{the phase norm}}\label{s6.1}
For a polynomial $h$ of degree below $q$, we compare $\|h(J)\|_{2}$ with $q^{-1/2}\|h(J_{q})\|_{\mathrm{HS}}$. The sign change $\delta_{n}\mapsto(-1)^{n}\delta_{n}$ fixes $\delta_{0}$ and conjugates $J_{x}$ to $J_{x+1}$. Hence $\|h(J_{x})\delta_{0}\|^{2}$ is $1$-periodic, and \eqref{2.14} gives
\begin{equation}\label{6.4}
    \|h(J)\|_{2}^{2}=\frac{1}{2}\int_{0}^{2}\|h(J_{x})\delta_{0}\|^{2}\,\mathrm{d}x=\int_{0}^{1}\|h(J_{x})\delta_{0}\|^{2}\,\mathrm{d}x.
\end{equation}
With the error from Lemma~\ref{l5.2},
\begin{equation}\label{6.5}
    \epsilon_{q}=C_{1}\biggl(\frac{1}{a}+\frac{\log(2q)}{a^{2}}(2q)^{C_{1}/a}\biggr),
\end{equation}
we will prove, whenever $\epsilon_{q}<1$,
\begin{equation}\label{6.6}
    (1-\epsilon_{q})^{2}\|h(J)\|_{2}^{2}\leqslant\frac{1}{q}\sum_{i=1}^{q}|h(x_{i})|^{2}\leqslant(1+\epsilon_{q})^{2}\|h(J)\|_{2}^{2}.
\end{equation}
The first inequality gives $g_{q}=(1-\epsilon_{q})^{-2}$ in \eqref{5.13}. Section~\ref{s8} uses both inequalities to compare consecutive scales.

Sampling $h(J_{x})\delta_{0}$ at $x=j\alpha$, $0\leqslant j<q$, gives the first $q$ columns of $h(J_{+})$ up to shifts. To recover $h(J_{q})$ from these columns, we construct a linear map that corrects for the rows beyond the block. We first estimate the products of Jacobi coefficients in its entries.\par
\endgroup

\begin{lemma}\leavevmode\label{l6.1}%
If $I\subseteq\{1,\ldots,q-1\}$ is a nonempty interval of integers, then
\begin{equation}\label{6.7}
    \sum_{r\in I}\frac{1}{|b_{r}|}\leqslant C\bigl(|I|\log(2q)+q\log(A+2)\bigr).
\end{equation}
Moreover,
\begin{equation}\label{6.8}
    \sum_{r=1}^{q-1}\frac{1}{|b_{r}|}\leqslant Cq\log(2q).
\end{equation}
\end{lemma}
\begin{proof}
Choose $q_{k}\leqslant |I|<q_{k+1}\leqslant q$, using the larger index if $q_{0}=q_{1}=1$. Split $I$ into $M=\lceil |I|/q_{k}\rceil$ blocks of at most $q_{k}$ consecutive integers. Then $M\leqslant A+2$ and $Mq_{k}\leqslant 2|I|$.\nopagebreak

Within each block the points $r\alpha\bmod 1$ are $1/(2q_{k})$-separated by the best-approximation property \cite{Khinchin}. Remove a point closest to $0\bmod 1$ from each block. The reciprocal distances to $0$ of the remaining points sum to at most $Cq_{k}\log(2q_{k})$ per block, hence at most $C|I|\log(2q)$ in total.\nopagebreak

The $M$ removed points are $1/(2q_{k+1})$-separated. Except for the one closest to $0$, they contribute at most $Cq_{k+1}\log(M+1)\leqslant Cq\log(A+2)$. The last point has nonzero index below $q$, so its reciprocal distance is at most $2q$. This proves \eqref{6.7} since $|b_{r}|\geqslant 4\|r\alpha\|_{\mathbb{T}}$. The $1/(2q)$-separation of $\{r\alpha\bmod 1:0\leqslant r<q\}$ gives \eqref{6.8}.
\end{proof}

For $1\leqslant j<q$, we have $|b_{q\pm j}|=|b_{\pm j}(q\alpha-p)|$ and $|b_{\pm j}|=|b_{j}|\geqslant 2/q$. Since $|b'_{\pm j}(x)|\leqslant 2\pi$, \eqref{6.1} and \eqref{6.2} give
\begin{equation}\label{6.9}
    \biggl|\biggl|\frac{b_{q\pm j}}{b_{j}}\biggr|-1\biggr|
    \leqslant\frac{2\pi|q\alpha-p|}{|b_{j}|}\leqslant\frac{2\pi}{aq|b_{j}|}\leqslant\frac{1}{2}.
\end{equation}
For $I$ as in Lemma~\ref{l6.1}, we apply the mean value theorem to $\log$ on $[1/2,3/2]$. By \eqref{6.9} and \eqref{6.7},
\begin{equation}\label{6.10}
    \sum_{j\in I}\biggl|\log\biggl|\frac{b_{q\pm j}}{b_{j}}\biggr|\biggr|
    \leqslant\frac{C}{aq}\sum_{j\in I}\frac{1}{|b_{j}|}\leqslant C\biggl(\frac{|I|\log(2q)}{aq}+\frac{\log(A+2)}{a}\biggr).
\end{equation}
Using \eqref{6.8} instead and exponentiating, we get
\begin{equation}\label{6.11}
    (2q)^{-C/a}\leqslant\biggl|\prod_{j=1}^{k}\frac{b_{q\pm j}}{b_{j}}\biggr|\leqslant(2q)^{C/a},\qquad 0\leqslant k<q.
\end{equation}

\begin{lemma}\leavevmode\label{l6.2}%
For $m\geqslant 0$, $j\in\mathbb{Z}$ and $0\leqslant l\leqslant m$,
\begin{equation}\label{6.12}
    [\pi_{m}(J_{x})]_{j+m-2l,j}
    =\prod_{s=1}^{l}\frac{b_{m+1-s}}{b_{s}}
     \prod_{s=1}^{m}b_{j-l+s}(x).
\end{equation}
All other entries in column $j$ vanish. For $J_{+}$, take $x=0$, $j\geqslant 0$ and retain only $l\leqslant j$.
\end{lemma}
\begin{proof}
Set $v_{m}=\pi_{m}(J_{x})\delta_{j}$. The cases $m=0,1$ follow from $\pi_{0}=1$ and $\pi_{1}(E)=E$. Assume \eqref{6.12} for $m-1$ and $m$, where $m\geqslant 1$. By \eqref{6.3} and \eqref{2.1},
\begin{equation*}
    v_{m+1}(k)=b_{k}(x)v_{m}(k-1)+b_{k+1}(x)v_{m}(k+1)-b_{m}^{2}v_{m-1}(k).
\end{equation*}
The right side vanishes unless $k=j+m+1-2l$ with $0\leqslant l\leqslant m+1$. For $l=0$ only the first term contributes, and for $l=m+1$ only the second. Each gives \eqref{6.12} directly.
For $1\leqslant l\leqslant m$, the entries $v_{m}(k-1)$, $v_{m}(k+1)$ and $v_{m-1}(k)$ correspond to $(m,l)$, $(m,l-1)$ and $(m-1,l-1)$ in \eqref{6.12}. Since $j-l+1=k+l-m$ and $j-l+m+1=k+l$, the product in the desired entry runs from $b_{k+l-m}(x)$ to $b_{k+l}(x)$. Substituting \eqref{6.12}, we factor out
\begin{equation*}
    \frac{\prod_{s=m+2-l}^{m}b_{s}}{\prod_{s=1}^{l}b_{s}}
    \prod_{s=k+l-m+1}^{k+l-1}b_{s}(x).
\end{equation*}
Each remaining term contains three Jacobi coefficients. Substituting \eqref{2.1} and canceling $2^{3}$, we are left to prove
\begin{equation}\label{6.13}
    \begin{aligned}
        &\sin(\pi(m+1-l)\alpha)\sin\bigl(\pi(x+k\alpha)\bigr)\sin\bigl(\pi(x+(k+l-m)\alpha)\bigr)\\
        &\quad+\sin(\pi l\alpha)\sin\bigl(\pi(x+(k+1)\alpha)\bigr)\sin\bigl(\pi(x+(k+l)\alpha)\bigr)\\
        &\quad-\sin(\pi l\alpha)\sin(\pi m\alpha)\sin(\pi(m+1-l)\alpha)\\
        &=\sin(\pi(m+1)\alpha)\sin\bigl(\pi(x+(k+l-m)\alpha)\bigr)\sin\bigl(\pi(x+(k+l)\alpha)\bigr).
    \end{aligned}
\end{equation}

For the last two terms on the left of \eqref{6.13}, the product-to-sum formula gives
\begin{equation*}
    \begin{aligned}
        &\sin\bigl(\pi(x+(k+1)\alpha)\bigr)\sin\bigl(\pi(x+(k+l)\alpha)\bigr)-\sin(\pi m\alpha)\sin(\pi(m+1-l)\alpha)\\
        &\quad=\frac{1}{2}\Bigl[\cos(\pi(2m+1-l)\alpha)-\cos\bigl(\pi(2x+(2k+l+1)\alpha)\bigr)\Bigr]\\
        &\quad=\sin\bigl(\pi(x+(k+l-m)\alpha)\bigr)\sin\bigl(\pi(x+(k+m+1)\alpha)\bigr).
    \end{aligned}
\end{equation*}
Factoring out $\sin\bigl(\pi(x+(k+l-m)\alpha)\bigr)$ from the left side of \eqref{6.13} leaves
\begin{equation*}
    \begin{aligned}
        &\sin(\pi(m+1-l)\alpha)\sin\bigl(\pi(x+k\alpha)\bigr)+\sin(\pi l\alpha)\sin\bigl(\pi(x+(k+m+1)\alpha)\bigr)\\
        &\quad=\frac{1}{2}\Bigl[\cos\bigl(\pi(x+(k+l-m-1)\alpha)\bigr)-\cos\bigl(\pi(x+(k+m+1+l)\alpha)\bigr)\Bigr]\\
        &\quad=\sin(\pi(m+1)\alpha)\sin\bigl(\pi(x+(k+l)\alpha)\bigr).
    \end{aligned}
\end{equation*}
This proves \eqref{6.13} without dividing by a phase factor. At $x=0$, $b_{0}=0$ separates the half-lines. For $l>j\geqslant 0$, the factor with $s=l-j$ in \eqref{6.12} vanishes.
\end{proof}

For an interval $I$, let $P_{I}$ be the coordinate projection onto its sites in the ambient lattice. We identify the range of $P_{[0,r)}$ with $\mathbb{C}^{r}$. Write $d_{m}=\prod_{s=1}^{m}b_{s}$ and, for $0\leqslant m\leqslant 2q-2$, set
\begin{equation}\label{6.14}
    w_{m}=\frac{\pi_{m}(J_{q})\delta_{0}}{d_{m}},\qquad W=[w_{0},\ldots,w_{2q-2}]=[I_{q},W_{\mathrm{ext}}].
\end{equation}
Indeed, for $m<q$ the first $m$ steps from $0$ stay below $q$, so $w_{m}=\delta_{m}$. Since the monic polynomials $\pi_{0},\ldots,\pi_{2q-2}$ form a basis, \eqref{6.14} gives
\begin{equation}\label{6.15}
    Wf(J_{+})\delta_{0}=f(J_{q})\delta_{0}\qquad(\deg f\leqslant 2q-2).
\end{equation}
Applying \eqref{6.15} to $f=h\pi_{j}$ and dividing both sides by $\prod_{s=1}^{j}b_{s}$ yields
\begin{equation}\label{6.16}
    Wh(J_{+})\delta_{j}=h(J_{q})\delta_{j},\qquad \deg h<q,\quad 0\leqslant j<q.
\end{equation}
To estimate $W_{\mathrm{ext}}$, define
\begin{equation}\label{6.17}
    V_{\mathrm{full}}=\frac{\pi_{q}(J_{+})P_{[0,q-1)}}{d_{q}}=\begin{bmatrix}V_{-}\\V_{+}\end{bmatrix}.
\end{equation}
In \eqref{6.17} we retain columns $0,\ldots,q-2$ and rows $0,\ldots,2q-2$, with the first $q$ rows in $V_{-}$ and the remaining rows in $V_{+}$. Taking $f=P\pi_{j}$ in \eqref{6.15} for $j\leqslant q-2$ gives $V_{-}+W_{\mathrm{ext}}V_{+}=0$ since $P(J_{q})=0$. For $0\leqslant l\leqslant j\leqslant q-2$, canceling the common factors in Lemma~\ref{l6.2} gives
\begin{equation}\label{6.18}
    (V_{\mathrm{full}})_{q+j-2l,j}
    =\prod_{s=1}^{l}\frac{b_{q+1-s}}{b_{s}}
     \prod_{s=1}^{j-l}\frac{b_{q+s}}{b_{s}}.
\end{equation}
Index $V_{+}$ from $0$ to $q-2$. It is upper triangular, with diagonal given by $l=0$ in \eqref{6.18}. For $0\leqslant k<k+2t\leqslant q-2$, its only nonzero entries above the diagonal are
\begin{equation}\label{6.19}
    (V_{+})_{k,k+2t}=\frac{b_{q}}{b_{t}}
    \prod_{s=1}^{t-1}\frac{b_{q-s}}{b_{s}}
    \prod_{s=1}^{k+t}\frac{b_{q+s}}{b_{s}}.
\end{equation}

\begin{lemma}\leavevmode\label{l6.3}%
Under \eqref{6.2},
\begin{equation}\label{6.20}
    \|V_{+}^{-1}\|\leqslant 2(2q)^{C/a},\qquad \|V_{-}\|\leqslant C\frac{\log(2q)}{a}(2q)^{C/a},
\end{equation}
and hence
\begin{equation}\label{6.21}
    W_{\mathrm{ext}}=-V_{-}V_{+}^{-1},\qquad \|W_{\mathrm{ext}}\|\leqslant C\frac{\log(2q)}{a}(2q)^{C/a}.
\end{equation}
\end{lemma}
\begin{proof}
Let $D$ and $R$ be diagonal with $D_{kk}=(2q)^{Kk/(aq)}$ and $R_{kk}=(V_{+})_{kk}=\prod_{s=1}^{k}\frac{b_{q+s}}{b_{s}}$, where $K$ is a large absolute constant. By \eqref{6.18} and \eqref{6.19},
\begin{equation*}
    F=DR^{-1}V_{+}D^{-1}=I+E,\qquad E_{k,k+2t}=(2q)^{-2Kt/(aq)}\frac{b_{q}}{b_{t}}
    \prod_{s=1}^{t-1}\frac{b_{q-s}}{b_{s}}
    \prod_{s=k+1}^{k+t}\frac{b_{q+s}}{b_{s}}.
\end{equation*}
Apply \eqref{6.10} to each nonempty product (of length $t-1$ or $t$). Since $|b_{q}|\leqslant 2\pi/(aq)$, choosing $K$ sufficiently large gives
\begin{equation*}
    |E_{k,k+2t}|\leqslant\frac{C(A+2)^{C/a}}{aq|b_{t}|}(2q)^{-Kt/(aq)}.
\end{equation*}
Each $t$ occurs at most once per row or column. Abel summation and \eqref{6.7} give
\begin{equation}\label{6.22}
    \begin{aligned}
        \sum_{t=1}^{q-1}\frac{(2q)^{-Kt/(aq)}}{|b_{t}|}
        &=\bigl(1-(2q)^{-K/(aq)}\bigr)\sum_{h=1}^{\infty}(2q)^{-Kh/(aq)}
          \sum_{t=1}^{\min(h,q-1)}\frac{1}{|b_{t}|}\\
        &\leqslant C\biggl(\frac{\log(2q)}{(2q)^{K/(aq)}-1}+q\log(A+2)\biggr)
        \leqslant C\biggl(\frac{aq}{K}+q\log(A+2)\biggr).
    \end{aligned}
\end{equation}
The last inequality uses $(2q)^{K/(aq)}-1\geqslant K\log(2q)/(aq)$. By \eqref{6.22} and \eqref{6.2}, the sum of the absolute values in each row or column is at most
\begin{equation*}
    C(A+2)^{C/a}\biggl(\frac{1}{K}+\frac{\log(A+2)}{a}\biggr)
    \leqslant Ce^{C/C_{0}}\biggl(\frac{1}{K}+\frac{1}{C_{0}}\biggr)\leqslant\frac{1}{2}
\end{equation*}
if $K$ and $C_{0}$ are large enough. Schur's test \cite{Schur} gives $\|E\|\leqslant 1/2$, so $\|F^{-1}\|\leqslant 2$. Since $V_{+}^{-1}=D^{-1}F^{-1}DR^{-1}$, \eqref{6.11} gives
\begin{equation*}
    \|V_{+}^{-1}\|\leqslant\|D^{-1}\|\,\|F^{-1}\|\,\|D\|\,\|R^{-1}\|
    \leqslant 2(2q)^{K(q-2)/(aq)}(2q)^{C/a}\leqslant 2(2q)^{C/a}.
\end{equation*}
In $V_{-}$ we have $q+j-2l<q$, so $l\geqslant 1$. The first product in \eqref{6.18} is
\begin{equation*}
    \frac{b_{q}}{b_{l}}\prod_{s=1}^{l-1}\frac{b_{q-s}}{b_{s}}.
\end{equation*}
For fixed $l$, the row $q+j-2l$ determines the column $j$ and conversely. Thus $|b_{q}|\leqslant 2\pi/(aq)$, \eqref{6.11} and \eqref{6.8} bound each absolute row or column sum by
\begin{equation*}
    \frac{C(2q)^{C/a}}{aq}\sum_{l=1}^{q-1}\frac{1}{|b_{l}|}\leqslant C\frac{\log(2q)}{a}(2q)^{C/a}.
\end{equation*}
Schur's test proves \eqref{6.20}. The identity $V_{-}+W_{\mathrm{ext}}V_{+}=0$ now gives \eqref{6.21}.
\end{proof}

We now compare the Hilbert--Schmidt norm of the first $q$ columns of $h(J_{0})$ with $\sqrt{q}\,\|h(J)\|_{2}$. By covariance, $h(J_{x})\delta_{j}=S^{j}\psi(x+j\alpha)$, where $\psi(x)=h(J_{x})\delta_{0}$. We compare these samples with $\psi(x+jp/q)$, whose squared norms have an exact average. Assume $1\leqslant m=\deg h<q$, since the constant case is immediate. Each step changes the site by $\pm1$ and contributes a frequency $\pm1$ in $e^{i\pi x}$. Thus $\psi_{r}$ contains only modes $e^{i\pi kx}$ with $|k|\leqslant m$ and $k\equiv r\pmod{2}$. For fixed $r$ these modes are orthogonal on $[0,1]$. Differentiation multiplies each by $i\pi k$, so Parseval's identity and \eqref{6.4} give, for every integer $v\geqslant 0$,
\begin{equation}\label{6.23}
    \int_{0}^{1}\|\psi^{(v)}(x)\|^{2}\,\mathrm{d}x
    \leqslant(\pi m)^{2v}\int_{0}^{1}\|\psi(x)\|^{2}\,\mathrm{d}x=(\pi m)^{2v}\|h(J)\|_{2}^{2}.
\end{equation}
By the same parity condition, $\|\psi^{(v)}\|^{2}$ has degree at most $m$ in $e^{2\pi ix}$. Since $m<q$ and $(p,q)=1$,
\begin{equation}\label{6.24}
    \sum_{j=0}^{q-1}\|\psi^{(v)}(x+jp/q)\|^{2}=q\int_{0}^{1}\|\psi^{(v)}(y)\|^{2}\,\mathrm{d}y.
\end{equation}
Expand $\psi$ in a Taylor series at $x+jp/q$ with increment $j(\alpha-p/q)$. By Minkowski's inequality, \eqref{6.23}--\eqref{6.24} and \eqref{6.1},
\begin{equation}\label{6.25}
    \begin{aligned}
        &\biggl(\sum_{j=0}^{q-1}\|\psi(x+j\alpha)-\psi(x+jp/q)\|^{2}\biggr)^{1/2}\\
        &\qquad\leqslant\sum_{v=1}^{\infty}\frac{\bigl((q-1)|\alpha-p/q|\pi m\bigr)^{v}}{v!}\sqrt{q}\,\|h(J)\|_{2}
        \leqslant(e^{\pi/a}-1)\sqrt{q}\,\|h(J)\|_{2}.
    \end{aligned}
\end{equation}
For $\psi'$ the same expansion starts at $v=0$ and uses $(\pi m)^{v+1}$ in place of $(\pi m)^{v}$. We obtain
\begin{equation}\label{6.26}
    \biggl(\sum_{j=0}^{q-1}\|\psi'(x+j\alpha)\|^{2}\biggr)^{1/2}\leqslant e^{\pi/a}\pi m\sqrt{q}\,\|h(J)\|_{2}.
\end{equation}

Differentiating the covariance identity and using \eqref{6.26}, we obtain
\begin{equation*}
    \begin{aligned}
        \|h(J_{x})P_{[0,q)}\|_{\mathrm{HS}}^{2}&=\sum_{j=0}^{q-1}\|\psi(x+j\alpha)\|^{2},\\
        \|\partial_{x}h(J_{x})P_{[0,q)}\|_{\mathrm{HS}}&\leqslant e^{\pi/a}\pi m\sqrt{q}\,\|h(J)\|_{2}.
    \end{aligned}
\end{equation*}

Since $b_{q}(p-q\alpha)=2\sin(\pi p)=0$, $J_{p-q\alpha}$ preserves the subspace supported on $n<q$. Hence $P_{[q,\infty)}h(J_{p-q\alpha})P_{[0,q)}=0$, which gives
\begin{equation*}
    P_{[q,\infty)}h(J_{0})P_{[0,q)}=\int_{p-q\alpha}^{0}P_{[q,\infty)}\partial_{x}h(J_{x})P_{[0,q)}\,\mathrm{d}x.
\end{equation*}
Taking Hilbert--Schmidt norms and using $m|p-q\alpha|<1/a$ from \eqref{6.1}, we obtain
\begin{equation}\label{6.27}
    \|P_{[q,\infty)}h(J_{0})P_{[0,q)}\|_{\mathrm{HS}}\leqslant\frac{\pi e^{\pi/a}}{a}\sqrt{q}\,\|h(J)\|_{2}.
\end{equation}
Since $b_{0}=0$ and $m<q$, $h(J_{0})P_{[0,q)}$ is supported on rows $0,\ldots,2q-2$. Split it into rows $0,\ldots,q-1$ ($B_{\mathrm{int}}$) and rows $q,\ldots,2q-2$ ($B_{\mathrm{ext}}$). Equation \eqref{6.16} gives $h(J_{q})=B_{\mathrm{int}}+W_{\mathrm{ext}}B_{\mathrm{ext}}$. Hence \eqref{6.27} gives
\begin{equation}\label{6.28}
    \Biggl\|\begin{bmatrix}h(J_{q})\\0\end{bmatrix}-\begin{bmatrix}B_{\mathrm{int}}\\B_{\mathrm{ext}}\end{bmatrix}\Biggr\|_{\mathrm{HS}}
    \leqslant\sqrt{1+\|W_{\mathrm{ext}}\|^{2}}\,\frac{\pi e^{\pi/a}}{a}\sqrt{q}\,\|h(J)\|_{2}.
\end{equation}
At $x=0$, \eqref{6.24} with $v=0$ shows that the columns $S^{j}\psi(jp/q)$, $0\leqslant j<q$, form a matrix of Hilbert--Schmidt norm $\sqrt{q}\,\|h(J)\|_{2}$. Replacing $jp/q$ by $j\alpha$ gives the columns of $h(J_{0})P_{[0,q)}$. Thus \eqref{6.25} and the reverse triangle inequality yield
\begin{equation*}
    \bigl|\|h(J_{0})P_{[0,q)}\|_{\mathrm{HS}}-\sqrt{q}\,\|h(J)\|_{2}\bigr|\leqslant(e^{\pi/a}-1)\sqrt{q}\,\|h(J)\|_{2}.
\end{equation*}
Combining this with \eqref{6.28} and dividing by $\sqrt{q}$, we obtain
\begin{equation*}
    \biggl|\frac{\|h(J_{q})\|_{\mathrm{HS}}}{\sqrt{q}}-\|h(J)\|_{2}\biggr|
    \leqslant\biggl(e^{\pi/a}-1+\frac{\pi e^{\pi/a}}{a}\sqrt{1+\|W_{\mathrm{ext}}\|^{2}}\biggr)\|h(J)\|_{2}.
\end{equation*}
\begin{samepage}%
By \eqref{6.21} in Lemma~\ref{l6.3}, the factor in parentheses is at most
\begin{equation*}
    C_{1}\biggl(\frac{1}{a}+\frac{\log(2q)}{a^{2}}(2q)^{C_{1}/a}\biggr)=\epsilon_{q}
\end{equation*}
for $C_{1}$ large enough in \eqref{6.5}. Since $\epsilon_{q}<1$, both bounds on $\|h(J_{q})\|_{\mathrm{HS}}/\sqrt{q}$ are nonnegative. Squaring and using $\|h(J_{q})\|_{\mathrm{HS}}^{2}=\sum_{i}|h(x_{i})|^{2}$ proves \eqref{6.6}. Solving for the phase norm gives the first estimate in \eqref{5.13},
\end{samepage}%
\begin{equation*}
    \frac{1}{q(1+\epsilon_{q})^{2}}\sum_{i=1}^{q}|h(x_{i})|^{2}\leqslant\|h(J)\|_{2}^{2}\leqslant\frac{g_{q}}{q}\sum_{i=1}^{q}|h(x_{i})|^{2},\qquad g_{q}=(1-\epsilon_{q})^{-2}.
\end{equation*}

\subsection{Upper bound for \texorpdfstring{$\|\sum_{i=1}^{q}L_{i}^{2}\|$}{the sum of squares of the Lagrange polynomials}}\label{s6.2}
Assume $\epsilon_{q}<1$. We first bound $\|h(J_{x})\|$ in terms of $\|h(J)\|_{2}$ for $\deg h<q$. Let $Q_{k}$ project onto the block $[kq,(k+1)q)$, $k\in\mathbb{Z}$. For $\psi(x)=h(J_{x})\delta_{0}$, covariance and the triangle inequality applied to \eqref{6.24}--\eqref{6.25} give
\begin{equation*}
    \|h(J_{x})Q_{k}\|_{\mathrm{HS}}^{2}=\sum_{j=0}^{q-1}\|\psi(x+(kq+j)\alpha)\|^{2}\leqslant qe^{2\pi/a}\|h(J)\|_{2}^{2}.
\end{equation*}
Since $J_{x}$ is tridiagonal, $[J_{x}^{r}]_{ij}=0$ for $|i-j|>r$, so $[h(J_{x})]_{ij}=0$ for $|i-j|\geqslant q$. Thus $Q_{l}h(J_{x})Q_{k}=0$ for $|k-l|>1$. For finitely supported $u$, put $u_{k}=Q_{k}u$. Using $\|h(J_{x})Q_{k}\|\leqslant\|h(J_{x})Q_{k}\|_{\mathrm{HS}}$ and Cauchy--Schwarz for the three terms in each block gives
\begin{equation*}
    \begin{aligned}
        \|h(J_{x})u\|^{2}&=\sum_{l}\Biggl\|\sum_{|k-l|\leqslant 1}Q_{l}h(J_{x})u_{k}\Biggr\|^{2}
        \leqslant 3\sum_{l}\sum_{|k-l|\leqslant 1}\|Q_{l}h(J_{x})u_{k}\|^{2}\\
                         &=3\sum_{k}\|h(J_{x})u_{k}\|^{2}\leqslant 3qe^{2\pi/a}\|h(J)\|_{2}^{2}\,\|u\|^{2}.
    \end{aligned}
\end{equation*}
By density,
\begin{equation}\label{6.29}
    \|h(J_{x})\|^{2}\leqslant 3qe^{2\pi/a}\|h(J)\|_{2}^{2},\qquad \deg h<q.
\end{equation}
For $h_{v}=\sum_{i}v_{i}\ell_{i}$ with $\sum_{i}|v_{i}|^{2}=1$, interpolation and \eqref{6.6} give $q\|h_{v}(J)\|_{2}^{2}\leqslant(1-\epsilon_{q})^{-2}$. Hence for every $E\in\sigma(J_{x})$, \eqref{6.29} yields
\begin{equation*}
    \sum_{i}\ell_{i}(E)^{2}=\sup_{\|v\|=1}|h_{v}(E)|^{2}\leqslant\sup_{\|v\|=1}\|h_{v}(J_{x})\|^{2}\leqslant\frac{3e^{2\pi/a}}{(1-\epsilon_{q})^{2}}.
\end{equation*}
Functional calculus and the supremum over $x$ give the second estimate in \eqref{5.13},
\begin{equation}\label{6.30}
    \biggl\|\sum_{i=1}^{q}L_{i}^{2}\biggr\|\leqslant\frac{3e^{2\pi/a}}{(1-\epsilon_{q})^{2}}=K_{q}.
\end{equation}

\subsection{Upper bound for \texorpdfstring{$\|P(J)\|$}{the norm of the characteristic polynomial}}\label{s6.3}
Reversing the factors and applying the finite $q$-binomial theorem \cite[Eq.~17.2.35]{DLMF} with base $e^{2\pi i\alpha}$ gives
\begin{equation*}
    \prod_{s=1}^{m}b_{j-l+s}(x)=i^{-m}\sum_{k=0}^{m}(-1)^{k}\biggl(\prod_{s=1}^{k}\frac{b_{m+1-s}}{b_{s}}\biggr)
    e^{\pi i(m-2k)(x+(j-l+(m+1)/2)\alpha)}.
\end{equation*}
By \eqref{2.5}--\eqref{2.6},
\begin{equation*}
    W_{r,s,x}\delta_{j}=i^{s-r}\exp\biggl(\pi i(r-s)\biggl[x+\biggl(j+\frac{r+s+1}{2}\biggr)\alpha\biggr]\biggr)\delta_{j+r+s}.
\end{equation*}
For $r=m-k-l$ and $s=k-l$, we have $s-r=2k-m$ and $r+s=m-2l$. Substitution in \eqref{6.12} therefore gives
\begin{equation}\label{6.31}
    \pi_{m}(J)=\sum_{k,l=0}^{m}
    \biggl(\prod_{s=1}^{k}\frac{b_{m+1-s}}{b_{s}}\biggr)
    \biggl(\prod_{s=1}^{l}\frac{b_{m+1-s}}{b_{s}}\biggr)W_{m-k-l,k-l}.
\end{equation}
For $m=q$ the first product equals $1$ at $k=0$ and $k=q$. For $1\leqslant k<q$ we separate the factor $b_{q}$ as in \eqref{6.19}. Since $|b_{q}|\leqslant 2\pi/(aq)$, \eqref{6.11} and \eqref{6.8} give
\begin{equation*}
    \sum_{k=1}^{q-1}\biggl|\frac{b_{q}}{b_{k}}
    \prod_{s=1}^{k-1}\frac{b_{q-s}}{b_{s}}\biggr|
    \leqslant\frac{C(2q)^{C/a}}{aq}\sum_{k=1}^{q-1}\frac{1}{|b_{k}|}
    \leqslant C\frac{\log(2q)}{a}(2q)^{C/a}.
\end{equation*}
Each $W_{r,s}$ is unitary, so \eqref{6.31} gives the third estimate in \eqref{5.13},
\begin{equation}\label{6.32}
    \|P(J)\|=\|\pi_{q}(J)\|\leqslant\biggl(2+C_{1}\frac{\log(2q)}{a}(2q)^{C_{1}/a}\biggr)^{2}=R_{q}.
\end{equation}

\subsection{Lower bound for \texorpdfstring{$|P_{i}|\sigma_{i}$}{the weighted derivative at each eigenvalue}}\label{s6.4}
For $1\leqslant j<q$, $|\sin(\pi jp/q)|\geqslant 2\operatorname{dist}(pj,q\mathbb{Z})/q$. By \eqref{6.1} and \eqref{6.2},
\begin{equation*}
    \biggl|\frac{b_{j}}{2\sin(\pi jp/q)}-1\biggr|
    \leqslant\frac{\pi j|\alpha-p/q|}{|\sin(\pi jp/q)|}
    \leqslant\frac{\pi}{2a\operatorname{dist}(pj,q\mathbb{Z})}\leqslant\frac{1}{2}.
\end{equation*}
Since $(p,q)=1$, each distance $1,\ldots,\lfloor q/2\rfloor$ occurs at most twice. Hence
\begin{equation*}
    \sum_{j=1}^{q-1}\biggl|\log\biggl|\frac{b_{j}}{2\sin(\pi jp/q)}\biggr|\biggr|
    \leqslant C\sum_{s=1}^{\lfloor q/2\rfloor}\frac{1}{as}\leqslant C\frac{\log(2q)}{a}.
\end{equation*}
Since $\prod_{j=1}^{q-1}|2\sin(\pi jp/q)|=q$, exponentiating gives
\begin{equation}\label{6.33}
    (2q)^{-C/a}\leqslant\frac{1}{q}\prod_{j=1}^{q-1}|b_{j}|\leqslant(2q)^{C/a}.
\end{equation}

To estimate the ratio of the endpoint components, set
\begin{equation}\label{6.34}
    T=\frac{\pi_{q-1}(J_{q})}{d_{q-1}},\qquad
    A_{\mathrm{full}}=\frac{1}{d_{q-1}}\bigl[\pi_{q-1}(J_{+})\delta_{0},\ldots,\pi_{q-1}(J_{+})\delta_{q-1}\bigr].
\end{equation}
Take $m=q-1$ and $l=j-s$ in Lemma~\ref{l6.2}. For $1\leqslant s\leqslant j<q$, the second product in \eqref{6.12}, after normalization as in \eqref{6.34}, becomes
\begin{equation*}
    \frac{\prod_{v=1}^{q-1}b_{s+v}}{\prod_{v=1}^{q-1}b_{v}}
    =\frac{\prod_{v=q}^{q+s-1}b_{v}}{\prod_{v=1}^{s}b_{v}}
    =\frac{b_{q}}{b_{s}}
     \prod_{v=1}^{s-1}\frac{b_{q+v}}{b_{v}}.
\end{equation*}
For $s=0$ the ratio is $1$. Thus for $0\leqslant s\leqslant j<q$,
\begin{equation}\label{6.35}
    (A_{\mathrm{full}})_{q-1-j+2s,j}
    =\prod_{v=1}^{j-s}\frac{b_{q-v}}{b_{v}}
     \prod_{v=1}^{s}\frac{b_{q+v-1}}{b_{v}}.
\end{equation}
By \eqref{6.11}, the $s=0$ part of \eqref{6.35} has norm at most $(2q)^{C/a}$. Each $s\geqslant 1$ occurs at most once per row or column. Since $|b_{q}|\leqslant 2\pi/(aq)$, \eqref{6.11}, \eqref{6.8} and Schur's test give
\begin{equation}\label{6.36}
    \|A_{\mathrm{full}}\|\leqslant C(2q)^{C/a}\biggl(1+\frac{\log(2q)}{a}\biggr).
\end{equation}
By \eqref{6.16} and \eqref{6.34}, $T=WA_{\mathrm{full}}$. Since $\|W\|\leqslant 1+\|W_{\mathrm{ext}}\|$, Lemma~\ref{l6.3} and \eqref{6.36} give
\begin{equation}\label{6.37}
    \|T\|\leqslant C(2q)^{C/a}\biggl(1+\frac{\log(2q)}{a}\biggr)^{2}.
\end{equation}

Both endpoint components of $u_{i}$ are nonzero by the three-term recurrence. Since $T$ is a polynomial in $J_{q}$, $Tu_{i}$ is a multiple of $u_{i}$. Using $T=T^{*}$ and $T\delta_{0}=\delta_{q-1}$, we get
\begin{equation*}
    (Tu_{i})(0)=\langle T\delta_{0},u_{i}\rangle=u_{i}(q-1),\qquad
    Tu_{i}=\frac{u_{i}(q-1)}{u_{i}(0)}u_{i}.
\end{equation*}
Cramer's rule and the spectral expansion give
\begin{equation*}
    \frac{\prod_{j=1}^{q-1}b_{j}}{P(E)}
    =\langle\delta_{q-1},(E-J_{q})^{-1}\delta_{0}\rangle
    =\sum_{i}\frac{u_{i}(0)u_{i}(q-1)}{E-x_{i}}.
\end{equation*}
Taking residues at $E=x_{i}$ yields $P_{i}u_{i}(0)u_{i}(q-1)=\prod_{j=1}^{q-1}b_{j}$. Since $|u_{i}(q-1)/u_{i}(0)|\leqslant\|T\|$, \eqref{6.33} and \eqref{6.37} imply
\begin{equation}\label{6.38}
    \begin{aligned}
        |P_{i}|\sigma_{i}&=\biggl|\frac{u_{i}(0)}{u_{i}(q-1)}\biggr|\prod_{j=1}^{q-1}|b_{j}|
                       \geqslant\frac{q(2q)^{-C/a}}{\|T\|}\\
                       &\geqslant C_{1}^{-1}q(2q)^{-C_{1}/a}\biggl(1+\frac{\log(2q)}{a}\biggr)^{-2}=m_{q}q.
    \end{aligned}
\end{equation}
This proves the last estimate of \eqref{5.13} and completes the proof of Lemma~\ref{l5.2}.

\section{Selection of continued-fraction scales}\label{s7}
The estimates of Section~\ref{s6} require a large next partial quotient. We select such scales so that the errors tend to zero and the logarithms of consecutive selected denominators are asymptotic. The latter condition will allow the argument in Section~\ref{s8} to cover every large time. Set $A_{n}=\max_{1\leqslant k\leqslant n}a_{k}$. For increasing indices $(n_{j})$, write $Q_{j}=q_{n_{j}}$ and $B_{j}=a_{n_{j}+1}$.

\begin{proposition}\leavevmode\label{p7.1}%
For almost every $\alpha\in(0,1)$, there is an increasing sequence $(n_{j})$ such that, for all sufficiently large $n,j$,
\begin{equation}\label{7.1}
    \begin{gathered}
        B_{j}\geqslant\frac{n_{j}}{\sqrt{\log(n_{j}+2)}},\qquad A_{n}\leqslant C_{\alpha}n^{2},\qquad
        cn\leqslant\log q_{n}\leqslant C_{\alpha}n,\\
        \frac{n_{j+1}}{n_{j}}\longrightarrow 1,\qquad
        \frac{\log Q_{j+1}}{\log Q_{j}}\longrightarrow 1,\qquad \log Q_{j}\geqslant cj.
    \end{gathered}
\end{equation}
In particular, $B_{j}/\log(A_{n_{j}}+2)\to\infty$, $B_{j}=Q_{j}^{o(1)}$, and for any fixed $C>0$,
\begin{equation}\label{7.2}
    (2Q_{j})^{C/B_{j}}=\exp\bigl(O_{\alpha,C}(\sqrt{\log n_{j}})\bigr)=n_{j}^{o(1)},\qquad
    \frac{1+(2Q_{j})^{C/B_{j}}}{B_{j}}\longrightarrow 0,
\end{equation}
and
\begin{equation}\label{7.3}
    \frac{1}{B_{j}}+\frac{\log(2Q_{j})}{B_{j}^{2}}(2Q_{j})^{C/B_{j}}\longrightarrow 0.
\end{equation}
\end{proposition}
\begin{proof}
Let $\mathbb{P}$ be Lebesgue measure on $(0,1)$ and $\mathcal{F}_{n}$ the $\sigma$-algebra generated by $a_{1},\ldots,a_{n}$. On each cylinder of $\mathcal{F}_{n}$, the Gauss remainder $x=[0;a_{n+1},a_{n+2},\ldots]$ satisfies $\alpha=(p_{n}+p_{n-1}x)/(q_{n}+q_{n-1}x)$ \cite{Khinchin}, so $|\mathrm{d}\alpha/\mathrm{d}x|=(q_{n}+q_{n-1}x)^{-2}$ and the cylinder length is $(q_{n}(q_{n}+q_{n-1}))^{-1}$. Setting $r_{n}=q_{n-1}/q_{n}\in[0,1]$, the conditional distribution of $x$ on $(0,1)$ has density $(1+r_{n})(1+r_{n}x)^{-2}$. Since $a_{n+1}=\lfloor 1/x\rfloor$, integration over $0<x\leqslant 1/t$ gives, for every integer $t\geqslant 1$,
\begin{equation}\label{7.4}
    \mathbb{P}(a_{n+1}\geqslant t\mid\mathcal{F}_{n})=\frac{1+r_{n}}{t+r_{n}},\qquad
    \frac{1}{t+1}\leqslant\mathbb{P}(a_{n+1}\geqslant t\mid\mathcal{F}_{n})\leqslant\frac{2}{t}.
\end{equation}

Call $n$ good if $a_{n+1}\geqslant h_{n}:=\lceil n/\sqrt{\log(n+2)}\rceil$. Fix $\varepsilon>0$ and set $N_{k}=\lfloor(1+\varepsilon)^{k}\rfloor$. For $N_{k}\leqslant n<N_{k+1}$ and large $k$, $h_{n}+1\leqslant C_{\varepsilon}N_{k}/\sqrt{\log N_{k}}$. Hence \eqref{7.4} gives
\begin{equation*}
    \mathbb{P}(n\text{ is good}\mid\mathcal{F}_{n})\geqslant\frac{1}{h_{n}+1}\geqslant\lambda_{k}:=c_{\varepsilon}\frac{\sqrt{\log N_{k}}}{N_{k}}.
\end{equation*}
Let $F_{k,m}$ be the event that no index in $[N_{k},m)$ is good. This event belongs to $\mathcal{F}_{m}$, since it depends only on digits through $a_{m}$. Thus the tower property \cite{Durrett} gives, for $N_{k}\leqslant m<N_{k+1}$,
\begin{equation*}
    \begin{aligned}
        \mathbb{P}(F_{k,m+1})&=\mathbb{E}\bigl[\mathbf{1}_{F_{k,m}}\mathbb{P}(a_{m+1}<h_{m}\mid\mathcal{F}_{m})\bigr]\\
        &\leqslant(1-\lambda_{k})\mathbb{P}(F_{k,m}).
    \end{aligned}
\end{equation*}
Iterating and using $N_{k+1}-N_{k}\geqslant c_{\varepsilon}N_{k}$, we obtain
\begin{equation}\label{7.5}
    \mathbb{P}\bigl(\text{no good index in }[N_{k},N_{k+1})\bigr)\leqslant\exp\bigl(-c_{\varepsilon}\sqrt{\log N_{k}}\bigr).
\end{equation}
The right-hand side of \eqref{7.5} is summable in $k$. Borel--Cantelli therefore implies that every sufficiently late block contains a good index. This argument uses only the conditional bounds, with no independence assumption.

Enumerate the positive good indices in increasing order as $(n_{j})$. If $N_{k}\leqslant n_{j}<N_{k+1}$ with $k$ large, the next block contains a good index. Hence $n_{j+1}<N_{k+2}$ and
\begin{equation*}
    1\leqslant\frac{n_{j+1}}{n_{j}}<\frac{N_{k+2}}{N_{k}},\qquad
    \limsup_{j\to\infty}\frac{n_{j+1}}{n_{j}}\leqslant(1+\varepsilon)^{2}.
\end{equation*}
The definition of the good indices is independent of $\varepsilon$. Intersecting the preceding full-measure events over positive rational $\varepsilon$ and then letting $\varepsilon\downarrow 0$ gives $n_{j+1}/n_{j}\to 1$.

By \eqref{7.4}, $\mathbb{P}(a_{n}>n^{2})\leqslant 2/(n^{2}+1)$ for $n\geqslant 2$. Borel--Cantelli gives $a_{n}\leqslant n^{2}$ eventually almost surely, hence $A_{n}\leqslant C_{\alpha}n^{2}$. By Lévy's theorem \cite{Levy}, $n^{-1}\log q_{n}\to\pi^{2}/(12\log 2)>0$ almost surely. On the intersection of these full-measure events, $cn\leqslant\log q_{n}\leqslant C_{\alpha}n$ for large $n$, and
\begin{equation*}
    \frac{\log Q_{j+1}}{\log Q_{j}}=\frac{\log q_{n_{j+1}}/n_{j+1}}{\log q_{n_{j}}/n_{j}}\,\frac{n_{j+1}}{n_{j}}\longrightarrow 1.
\end{equation*}
Since $n_{j}\geqslant j$, we also have $\log Q_{j}\geqslant cj$ for large $j$. This proves \eqref{7.1} and gives $\mathcal{F}$ full measure by \eqref{1.4}--\eqref{1.5}.

Finally, $n_{j}/\sqrt{\log(n_{j}+2)}\leqslant B_{j}\leqslant(n_{j}+1)^{2}$ and $\log Q_{j}\asymp_{\alpha} n_{j}$ imply $B_{j}/\log(A_{n_{j}}+2)\to\infty$ and $B_{j}=Q_{j}^{o(1)}$. For $E_{j}=(2Q_{j})^{C/B_{j}}$,
\begin{equation*}
    \begin{aligned}
        \log E_{j}&\leqslant C_{\alpha,C}\sqrt{\log(n_{j}+2)},\\
        \frac{1+E_{j}}{B_{j}}+\frac{\log(2Q_{j})}{B_{j}^{2}}E_{j}
        &\leqslant C_{\alpha}\frac{\log(n_{j}+2)}{n_{j}}(1+E_{j})\longrightarrow 0.
    \end{aligned}
\end{equation*}
This proves \eqref{7.2}--\eqref{7.3}.
\end{proof}

\section{Proof of the lower bound for the Abel average}\label{s8}
Let $J_{r}$ be the leading $r\times r$ block of $J_{+}$, with eigenvalues $x_{i}^{(r)}$ and endpoint weights $\sigma_{i}^{(r)}$ as in \eqref{5.1}. Fix an irrational $\alpha$ and a strictly increasing sequence $Q_{j}$ of convergent denominators at which \eqref{6.6} holds with errors $0\leqslant\varepsilon_{j}<1$ tending to zero. For $q=Q_{j}$, $m=Q_{j+1}$ and every real polynomial $h$ of degree below $q$, the upper bound at $m$ and the lower bound at $q$ give
\begin{equation}\label{8.1}
    \operatorname{Tr}(h(J_{m})^{2})\leqslant\kappa_{j}\operatorname{Tr}(h(J_{q})^{2}),\qquad
    \kappa_{j}=\frac{m}{q}\biggl(\frac{1+\varepsilon_{j+1}}{1-\varepsilon_{j}}\biggr)^{2}.
\end{equation}
Assume also that
\begin{equation}\label{8.2}
    \frac{\log Q_{j+1}}{\log Q_{j}}\longrightarrow 1,\qquad \log Q_{j}\geqslant cj
\end{equation}
for some $c>0$ and all sufficiently large $j$.

\begin{proposition}\leavevmode\label{p8.1}%
Assume \eqref{6.6} and \eqref{8.2} as above. Suppose $D_{j}\geqslant 1$, $\log D_{j}=o(\log Q_{j})$, and
\begin{equation}\label{8.3}
    G_{\alpha}(\eta)\geqslant\frac{Q_{j}}{D_{j}}\sum_{i=1}^{Q_{j}}
    \frac{(\sigma_{i}^{(Q_{j})})^{2}}{(\sigma_{i}^{(Q_{j})})^{2}+(\eta Q_{j})^{2}},\qquad \eta>0.
\end{equation}
Then for every $\varepsilon>0$ there exists $c_{\varepsilon}>0$ such that for all sufficiently large $T$,
\begin{equation}\label{8.4}
    G_{\alpha}(1/T)\geqslant c_{\varepsilon}\frac{T^{1-\varepsilon}}{\log T},\qquad
    \mathcal{M}_{J}(T)\geqslant T^{1-\varepsilon}.
\end{equation}
For every $\alpha\in\mathcal{F}$, the sequence $Q_{j}=q_{n_{j}}$ in \eqref{1.5} satisfies these hypotheses after finitely many initial terms are discarded.
\end{proposition}
In particular, $\liminf_{T\to\infty}\log\mathcal{M}_{J}(T)/(2\log T)\geqslant 1/2$. The constants in \eqref{8.4} may depend on the fixed frequency and the chosen sequences.
\begin{proof}
We first verify the hypotheses for $\alpha\in\mathcal{F}$. Choose $(n_{j})$ as in \eqref{1.5} and write $n=n_{j}$, $q=Q_{j}=q_{n}$ and $a=a_{n+1}$. By \eqref{1.4} and $q_{n+2}\geqslant 2q_{n}$, we have $A_{n}=O_{\alpha}(n^{2})$ and $\log Q_{j}\asymp_{\alpha} n$. Thus $n_{j}\geqslant j$ and \eqref{1.5} give \eqref{8.2}. Since $a\geqslant n/\sqrt{\log(n+2)}$, we have $a/\log(A_{n}+2)\to\infty$, so the hypothesis \eqref{6.2} of Section~\ref{s6} holds for all large $j$.

To track the constants in \eqref{5.13}, set
\begin{equation*}
    \xi_{j}=\frac{\log(2q)}{a}=O_{\alpha}\bigl(\sqrt{\log(n+2)}\bigr),\qquad
    E_{j}=(2q)^{C_{1}/a}=\exp(C_{1}\xi_{j})=n^{o(1)}.
\end{equation*}
The error in \eqref{6.5} satisfies
\begin{equation*}
    \varepsilon_{j}=\epsilon_{q}=\frac{C_{1}}{a}(1+\xi_{j}E_{j})
    \leqslant C_{\alpha}\frac{\log(n+2)}{n}(1+E_{j})=n^{-1+o(1)}\longrightarrow 0.
\end{equation*}
After discarding finitely many terms and relabeling, we have $\varepsilon_{j}\leqslant 1/2$ for all $j$. For $m=Q_{j+1}$ and any real polynomial $h$ of degree below $q$, the two bounds in \eqref{6.6} give
\begin{equation*}
    \frac{\operatorname{Tr}(h(J_{m})^{2})}{m(1+\varepsilon_{j+1})^{2}}
    \leqslant\|h(J)\|_{2}^{2}\leqslant\frac{\operatorname{Tr}(h(J_{q})^{2})}{q(1-\varepsilon_{j})^{2}}.
\end{equation*}
This proves \eqref{8.1} with the stated $\kappa_{j}$.

It remains to verify the resolvent estimate \eqref{8.3} with a loss of order $Q_{j}^{o(1)}$. By \eqref{6.6}, \eqref{6.30}, \eqref{6.32} and \eqref{6.38}, the four constants in Lemma~\ref{l5.2} satisfy
\begin{equation*}
    \begin{aligned}
        g_{q}&=(1-\varepsilon_{j})^{-2}=1+o(1), & K_{q}&=3e^{2\pi/a}g_{q}=3+o(1),\\
        R_{q}&=(2+C_{1}\xi_{j}E_{j})^{2}=n^{o(1)}, & m_{q}^{-1}&=C_{1}(1+\xi_{j})^{2}E_{j}=n^{o(1)}.
    \end{aligned}
\end{equation*}
For $q=Q_{j}$, we use the factor in \eqref{1.15} with $\Delta_{q}$ as in Proposition~\ref{p5.3},
\begin{equation*}
    D_{j}=\mathfrak{D}_{q}=\max\biggl\{1,\frac{g_{q}\Delta_{q}}{c_{*}^{2}}\biggr\},\qquad
    \Delta_{q}=\max\biggl\{\frac{4R_{q}^{2}}{m_{q}^{2}},K_{q}\biggr\}.
\end{equation*}
Since $g_{q}$ and $K_{q}$ are bounded and $E_{j}\geqslant 1$, we have $1\leqslant D_{j}\leqslant C(1+\xi_{j})^{8}E_{j}^{6}$. Hence
\begin{equation*}
    0\leqslant\frac{\log D_{j}}{\log Q_{j}}\leqslant\frac{C(1+\xi_{j})}{\log Q_{j}}\leqslant C_{\alpha}\frac{\sqrt{\log(n+2)}}{n}\longrightarrow 0.
\end{equation*}
Since $c_{*}^{2}q/(g_{q}\Delta_{q})\geqslant Q_{j}/D_{j}$, the second inequality in \eqref{5.16} implies \eqref{8.3} for all $\eta>0$.

We now prove \eqref{8.4} for any sequence satisfying the hypotheses. Fix $T$ sufficiently large and choose $N$ by $Q_{N-1}<4T\leqslant Q_{N}$. For each block size $q$ write
\begin{equation}\label{8.5}
    S_{q}(s)=\sum_{i=1}^{q}\frac{(\sigma_{i}^{(q)})^{2}}{\sigma_{i}^{(q)}+s},\qquad
    \Psi_{q}(T)=\frac{q}{T}\sum_{i=1}^{q}\frac{(\sigma_{i}^{(q)})^{2}}{(\sigma_{i}^{(q)})^{2}+(q/T)^{2}}.
\end{equation}
Choose $k$ to maximize $\Psi_{Q_{k}}(T)/D_{k}$ over $1\leqslant k\leqslant N$. By \eqref{8.3} and \eqref{8.5}, $G_{\alpha}(1/T)\geqslant T\Psi_{Q_{k}}(T)/D_{k}$.

For $v>0$, interpolation lets us minimize each $\sigma_{i}^{(r)}(1-y)^{2}+vy^{2}$ independently at $y=h(x_{i}^{(r)})=\sigma_{i}^{(r)}/(\sigma_{i}^{(r)}+v)$. Summing the minima gives
\begin{equation}\label{8.6}
    1-S_{r}(v)=\min_{\substack{h\in\mathbb{R}[x]\\\deg h<r}}\bigl\{\|(I-h(J_{r}))\delta_{0}\|^{2}+v\operatorname{Tr}(h(J_{r})^{2})\bigr\}.
\end{equation}
Let $q=Q_{j}$ and $m=Q_{j+1}$, and suppose $\deg h<q$. Since $J_{m}$ is tridiagonal, we obtain $h(J_{m})\delta_{0}$ by appending $m-q$ zeros to $h(J_{q})\delta_{0}$. Thus the endpoint term is unchanged. Using the minimizer for $1-S_{q}(\kappa_{j}v)$ as a trial polynomial for $1-S_{m}(v)$ in \eqref{8.6} and applying \eqref{8.1} gives
\begin{equation}\label{8.7}
    S_{q}(\kappa_{j}v)\leqslant S_{m}(v),\qquad v>0.
\end{equation}
\begin{samepage}%
For $j<N$, set $\Lambda_{j}=\sqrt{\kappa_{j}m/q}=(m/q)(1+\varepsilon_{j+1})/(1-\varepsilon_{j})$, $s=q/T$ and $u=m/T$. Since $\kappa_{j}u/\Lambda_{j}=\Lambda_{j}s$, \eqref{8.7} gives $S_{q}(\Lambda_{j}s)\leqslant S_{m}(u/\Lambda_{j})$. For $w,v>0$ and $\Lambda\geqslant 1$, both differences
\begin{equation*}
    \frac{w^{2}}{w+v}-\frac{w^{2}}{w+\Lambda v},\qquad
    \frac{w^{2}}{w+v/\Lambda}-\frac{w^{2}}{w+v}
\end{equation*}
are bounded above by $(\Lambda-1)vw^{2}/(w^{2}+v^{2})$, as is seen by putting each difference over a common denominator. Summing with $v=s$ at scale $q$ and $v=u$ at scale $m$ yields
\begin{equation}\label{8.8}
    \begin{aligned}
        S_{q}(q/T)-S_{m}(m/T)&\leqslant S_{q}(s)-S_{q}(\Lambda_{j}s)+S_{m}(u/\Lambda_{j})-S_{m}(u)\\
        &\leqslant(\Lambda_{j}-1)\bigl(\Psi_{q}(T)+\Psi_{m}(T)\bigr).
    \end{aligned}
\end{equation}
\end{samepage}%

Set $L(T)=\sum_{j<N}(\Lambda_{j}-1)(D_{j}+D_{j+1})$. The endpoint weights are positive and sum to one, so $S_{Q_{1}}(Q_{1}/T)\to 1$ as $T\to\infty$ and $S_{Q_{N}}(Q_{N}/T)\leqslant T/Q_{N}\leqslant 1/4$. By \eqref{8.2} and $\log D_{j}=o(\log Q_{j})$, the quantities $Q_{j+1}/Q_{j}$, $D_{j}$ and $D_{j+1}$ are all $Q_{j}^{o(1)}$. Since $\varepsilon_{j}\to 0$, each summand in $L(T)$ is at most $C_{\varepsilon}Q_{j}^{\varepsilon}$ for every $\varepsilon>0$. As $Q_{j}<4T$ for $j<N$ and $\log Q_{N-1}\geqslant c(N-1)$ for large $T$, we get $N=O(\log T)$ and $L(T)\leqslant C_{\varepsilon}T^{\varepsilon}\log T$.

The choice of $k$ gives $\Psi_{Q_{j}}(T)\leqslant D_{j}\Psi_{Q_{k}}(T)/D_{k}$ for every $j\leqslant N$. Using \eqref{8.8} and the endpoint estimates, we obtain
\begin{equation}\label{8.9}
    \begin{aligned}
        G_{\alpha}(1/T)&\geqslant\frac{T\Psi_{Q_{k}}(T)}{D_{k}}\\
        &\geqslant\frac{T}{L(T)}\sum_{j<N}(\Lambda_{j}-1)\bigl(\Psi_{Q_{j}}(T)+\Psi_{Q_{j+1}}(T)\bigr)\\
        &\geqslant\frac{T}{L(T)}\sum_{j<N}\bigl(S_{Q_{j}}(Q_{j}/T)-S_{Q_{j+1}}(Q_{j+1}/T)\bigr)\\
        &=\frac{T}{L(T)}\bigl(S_{Q_{1}}(Q_{1}/T)-S_{Q_{N}}(Q_{N}/T)\bigr)\\
        &\geqslant\frac{T}{2L(T)}\geqslant c_{\varepsilon}\frac{T^{1-\varepsilon}}{\log T}.
    \end{aligned}
\end{equation}
Combining \eqref{4.7} with \eqref{8.9} at $T/2$ and exponent $\varepsilon/2$, we obtain
\begin{equation*}
    \mathcal{M}_{J}(T)=4G_{\alpha}(2/T)\geqslant 4c_{\varepsilon/2}\frac{(T/2)^{1-\varepsilon/2}}{\log(T/2)}\geqslant T^{1-\varepsilon}
\end{equation*}
for all sufficiently large $T$. This proves \eqref{8.4} and hence \eqref{1.12} for every $\alpha\in\mathcal{F}$.
\end{proof}

\section{Completion of Theorem~\ref{t1.1}}\label{s9}
\begin{samepage}%
We first prove a lemma to remove the time average.
\begin{lemma}\leavevmode\label{l9.1}%
For every irrational $\alpha$ and all $0<t\leqslant T$,
\begin{equation}\label{9.1}
    M_{J}(t)\geqslant\biggl(\frac{t}{T}\biggr)^{2}\bigl(\mathcal{M}_{J}(T)-5\mathcal{M}_{J}(t)\bigr).
\end{equation}
\end{lemma}
\end{samepage}%
\begin{proof}
\postdisplaypenalty=10000\relax
Set $F(r)=\nu_{\alpha}([-r,r])$. Since $1-\cos x\geqslant x^{2}/4$ for $|x|\leqslant 1$, restricting \eqref{4.8} to $|\lambda|\leqslant 1/t$ gives $M_{J}(t)\geqslant t^{2}F(1/t)$. This includes any atom at zero, where the kernel equals $2t^{2}$. By \eqref{4.5} and \eqref{4.7}, the kernel of $\mathcal{M}_{J}(T)$ is bounded by $T^{2}$ on this interval. For $|\lambda|>1/t$,
\begin{equation*}
    \frac{4}{\lambda^{2}+4/T^{2}}\leqslant\frac{4}{\lambda^{2}}\leqslant 5\cdot\frac{4}{\lambda^{2}+4/t^{2}}.
\end{equation*}
Integrating against $\nu_{\alpha}$ gives
\begin{equation*}
    \mathcal{M}_{J}(T)\leqslant T^{2}F(1/t)+5\mathcal{M}_{J}(t)\leqslant\frac{T^{2}}{t^{2}}M_{J}(t)+5\mathcal{M}_{J}(t),
\end{equation*}
which is equivalent to \eqref{9.1}.
\end{proof}

\begin{proof}[Proof of Theorem~\ref{t1.1}]
\postdisplaypenalty=10000\relax
Fix $\alpha\in\mathcal{F}$. Since $q_{n+2}\geqslant 2q_{n}$, the condition $q_{n}\leqslant vt$ in \eqref{3.5} implies $n\leqslant C\log(2+t)$. Thus the sum has at most $C\log(2+t)$ terms. Enlarging $C_{\alpha}$ to cover the finitely many exceptions in \eqref{1.4}, we have for each such $n$
\begin{equation*}
    \frac{q_{n+1}}{q_{n}}\leqslant a_{n+1}+1\leqslant C_{\alpha}(n+1)^{2}\leqslant C_{\alpha}[\log(2+t)]^{2}.
\end{equation*}
Using \eqref{3.5} for $t\geqslant 2$ and $M_{J}(t)\leqslant 4t^{2}$ from \eqref{4.8} for $0\leqslant t\leqslant 2$, we obtain
\begin{equation}\label{9.2}
    M_{J}(t)\leqslant C_{\alpha}(1+t)[\log(2+t)]^{5},\qquad t\geqslant 0.
\end{equation}
Substituting $t=Tu$ in \eqref{1.11} and using \eqref{9.2} gives
\begin{equation*}
    \mathcal{M}_{J}(T)=2\int_{0}^{\infty}e^{-2u}M_{J}(Tu)\,\mathrm{d}u
    \leqslant C_{\alpha}(1+T)[\log(2+T)]^{5},
\end{equation*}
where we used $\log(2+Tu)\leqslant\log(2+T)+\log(1+u)$. Together with \eqref{8.4} in Proposition~\ref{p8.1}, this yields $\mathcal{M}_{J}(T)=T^{1+o(1)}$.

Fix $0<\delta<1$ and set $T=t^{1+\delta}$. Then
\begin{equation*}
    \frac{\mathcal{M}_{J}(T)}{\mathcal{M}_{J}(t)}=t^{\delta+o(1)}\longrightarrow\infty.
\end{equation*}
For all sufficiently large $t$, we thus have $5\mathcal{M}_{J}(t)\leqslant\frac{1}{2}\mathcal{M}_{J}(T)$. Lemma~\ref{l9.1} gives
\begin{equation*}
    M_{J}(t)\geqslant\frac{1}{2}t^{-2\delta}\mathcal{M}_{J}(t^{1+\delta})=t^{1-\delta+o(1)}.
\end{equation*}
Lemma~\ref{l2.1} gives $m_{\alpha}(t)=\frac{1}{2}M_{J}(t)$. By \eqref{1.3}, the last inequality and \eqref{9.2} imply
\begin{equation*}
    \frac{1-\delta}{2}\leqslant\beta_{2}^{-}(\alpha)\leqslant\beta_{2}^{+}(\alpha)\leqslant\frac{1}{2}.
\end{equation*}
Letting $\delta\downarrow 0$ gives \eqref{1.7} and hence \eqref{1.6},
\begin{equation*}
    \beta_{2}^{-}(\alpha)=\beta_{2}^{+}(\alpha)=\frac{1}{2},\qquad\text{or equivalently,}\qquad m_{\alpha}(t)=t^{1+o(1)}.\qedhere
\end{equation*}
\end{proof}

\section*{Declaration of AI use}
\addcontentsline{toc}{section}{Declaration of AI use}
The authors formulated the problem, then worked with ChatGPT to explore possible proof strategies and refine the exposition. The authors independently verified all mathematical arguments in the manuscript and take full responsibility for its content.

\section*{Acknowledgments}
\addcontentsline{toc}{section}{Acknowledgments}
Jiangong You is supported by NSFC grants 12531006 and 12526201 and the Nankai Zhide Foundation.

\begin{samepage}
\small
\noindent Jiyang Li\\
Chern Institute of Mathematics, Nankai University\\
94 Weijin Road, Tianjin 300071, China\\
\href{mailto:2120260012@mail.nankai.edu.cn}{2120260012@mail.nankai.edu.cn}

\nobreak\medskip
\noindent Jiangong You\\
Chern Institute of Mathematics and LPMC, Nankai University\\
94 Weijin Road, Tianjin 300071, China\\
\href{mailto:jyou@nankai.edu.cn}{jyou@nankai.edu.cn}
\par
\end{samepage}
\end{document}